\documentclass[reqno,final,11pt]{amsart}

\usepackage[numbers]{natbib}
\usepackage{fancyhdr}
\usepackage{color}
\usepackage[hidelinks]{hyperref}
\usepackage{graphicx}
\usepackage{geometry}
\usepackage[utf8]{inputenc}
\usepackage[T1]{fontenc}
\usepackage{amsmath}
\usepackage{amssymb}
\usepackage{mathtools}
\usepackage{dsfont}
\usepackage{accents}

 \newtheorem{thm}{Theorem}[section]
 \newtheorem{cor}[thm]{Corollary}
 \newtheorem{lem}[thm]{Lemma}
 \newtheorem{prop}[thm]{Proposition}
 
 \theoremstyle{definition}
 \newtheorem{defn}[thm]{Definition}
 \theoremstyle{remark}
 \newtheorem{rem}[thm]{Remark}
 \newtheorem{example}[thm]{Example}
 \numberwithin{equation}{section}
 \newcommand{\eps}{\varepsilon}
 
 \newcommand{\R}{{\mathbb{R}}}
 
 \newcommand{\N}{{\mathbb{N}}}
 \newcommand{\Rd}{{\R^d}}

\newcommand{\calB}{\mathcal{B}}
\newcommand{\calL}{\mathcal{L}}
\newcommand{\Bb}{\calB_b(\Rd)}

 \newcommand{\V}{{\mathcal V}}

 \renewcommand{\P}{{\mathbb P}}
 \newcommand{\E}{{\mathbb E}}
 \DeclareMathOperator{\dist}{dist}
 
 \DeclareMathOperator{\supp}{supp}

\title[Ground states of Feynman-Kac operators for L\'evy-type processes]
 {Ground states of Feynman-Kac operators for L\'evy-type processes}

\author[T. Kulczycki, M. Ryznar, K. Sztonyk]{Tadeusz Kulczycki, Michał Ryznar, Kinga Sztonyk}

\thanks{T. Kulczycki, M. Ryznar and K. Sztonyk were supported in part by the National Science Centre, Poland,
grant no. 2023/49/B/ST1/03964}

\address{Faculty of Pure and Applied Mathematics, Wroc{\l}aw University of Science and Technology, Wybrze{\.z}e Wyspia{\'n}skiego 27, 50-370 Wroc{\l}aw, Poland.}
\email{tadeusz.kulczycki@pwr.edu.pl}
\email{michal.ryznar@pwr.edu.pl}
\email{kinga.sztonyk@pwr.edu.pl}

\keywords{nonlocal Schr\"odinger operators, Feynman-Kac semigroups, ground states, L\'evy-type processes}
\subjclass[2020]{Primary 60J76, Secondary 47D08}
\date{}

\begin{document}

\begin{abstract}
We study Feynman-Kac semigroups $\{T_t\}_{t > 0}$ with confining potentials associated with solutions to SDEs driven by symmetric L{\'e}vy processes in $\R^d$ whose components are independent and identically distributed. Following the approach of Guillin, Lu, Nectoux and Wu, we show, under appropriate assumptions, that each operator $T_t$ is compact on $\Bb$ and that there exists a strictly positive common eigenfunction (a ground state) corresponding to the spectral radius of $T_t$ for every $t > 0$. Under additional assumptions on the potential and the L{\'e}vy measure, we show pointwise upper and lower bounds for the ground state. The upper bounds are based on a maximal inequality for L{\'e}vy-type processes and estimates of $T_t 1_{\R^d}$. The lower bounds are obtained by constructing chains of admissible jumps of the solutions to the SDEs.
\end{abstract}

\maketitle

\section{Introduction}

We study the following stochastic differential equation
\begin{equation}
	\label{main}
	dX_t = A(X_{t-}) \, dZ_t, \quad X_0 = x \in \R^d. 
\end{equation}
We are interested in the Feynman-Kac semigroup of operators
\begin{equation}
\label{Feynman-Kac}
T_t f(x)
=
\mathbb{E}^x
\left(
f(X_t)e^{-\int_0^t V(X_s)\,ds}.
\right)
\end{equation}

Processes of the form \eqref{main} are L{\'e}vy-type processes with a state dependent jump mechanism. The matrix $A(x)$ modifies the local scales and directions of the jumps and thus provides a natural way of representing spatial heterogeneity and anisotropy. Closely related stable and non-local models have been used to describe anomalous transport in heterogeneous porous media \cite{SBMW2001}, L{\'e}vy flights in inhomogeneous media \cite{BG2003}, and anisotropic anomalous diffusion generated by non-local operators \cite{DWZ2020}. Although these models do not coincide with \eqref{main} in every detail, they provide a concrete applied motivation for the study of jump processes whose 
L{\'e}vy kernel depends on the current position.

In the probabilistic interpretation, the multiplicative functional in \eqref{Feynman-Kac} describes position-dependent killing or absorption at rate $V$. Feynman-Kac formulas for L{\'e}vy models with killing arise, for instance, in probability theory and mathematical finance \cite{G2016}. L{\'e}vy-Schr{\"o}dinger semigroups with external potentials also occur in the study of jump motion in inhomogeneous energy landscapes, where the ground state and the lowest eigenvalue play a key role in the localization and stationary behavior of the process \cite{KL2016}. Closely related principal spectral quantities play a central role in non-local population models with long-range dispersal, where they yield persistence versus extinction criteria in heterogeneous environments \cite{BCV2016}. From this point of view, the principal eigenvalue and the positive ground state studied below are natural spectral objects associated with heterogeneous jump dynamics subject to confinement or killing. Pointwise estimates of the ground state quantify its spatial localization and describe how the confining potential and the jump mechanism jointly determine its decay at infinity.

We impose the following assumptions on the family of matrices $A=(A(x),x\in\R^d)$, the process $Z=(Z_t,t\geq 0)$, and the potential $V$.

{\bf{Assumptions (A0).}}
$A(x) = (a_{ij}(x))$ is a $d \times d$ matrix for each $x \in \R^d$ ($d \in \N$, $d \ge 2$). There are constants $\eta_1, \eta_2, \eta_3 > 0$, such that for any $x, y \in \R^d$, $i, j \in \{1,\ldots,d\}$
\begin{equation}
	\label{bounded}
	|a_{ij}(x)| \le \eta_1,
\end{equation}
\begin{equation}
	\label{determinant}
	\det(A(x)) \ge \eta_2,
\end{equation}
\begin{equation}
	\label{Lipschitz}
	|a_{ij}(x) - a_{ij}(y)| \le \eta_3 |x - y|.
\end{equation}
For notational convenience we may and do assume that $\eta_1, \eta_3\ge 1$.
\vskip 6pt

{\bf{Assumptions (Z0).}}
$Z_t=(Z_t^{(1)},\ldots,Z_t^{(d)})^T$, where
$Z_t^{(1)},\ldots,Z_t^{(d)}$ are independent, identically distributed
one-dimensional Lévy processes. For each $i\in\{1,\ldots,d\}$ the
characteristic exponent $\psi$ of the process $Z_t^{(i)}$ is given by
$$
\psi(\xi)
=
\int_{\R}(1-\cos(\xi x))\nu(x)\,dx,
$$
where $\nu(x)$ is the density of a symmetric, infinite Lévy measure
(i.e.
$\nu:\R\setminus\{0\}\to[0,\infty)$,
$\int_{\R}(x^2\wedge 1)\nu(x)\,dx<\infty$,
$\int_{\R}\nu(x)\,dx=\infty$,
$\nu(-x)=\nu(x)$ for $x\in\R\setminus\{0\}$).
There exists $\eta_4>0$ such that
$\nu\in C^1(0,\eta_4)$,
$\nu'(x)<0$ for $x\in(0,\eta_4)$ and
$-\nu'(x)/x$ is decreasing on $(0,\eta_4)$. $\nu$ is nonincreasing on $(0,\infty)$. 
$\psi$ satisfies a weak lower scaling condition
$\operatorname{WLSC}(\alpha,0,C)$ and a weak upper scaling condition
$\operatorname{WUSC}(\beta,1,\overline{C})$ for some constants
$0<\alpha\leq\beta<2$, $C,\overline{C}>0$
(the definitions of WLSC and WUSC are presented in Section 2).

{\bf{Assumptions (V0).}}
The function
$V:\R^d\to[0,\infty)$, called a potential, is continuous on $\R^d$
and satisfies
$$
\lim_{|x|\to\infty}V(x)=\infty.
$$

It is well known that under assumptions (A0) and (Z0) SDE (\ref{main}) has a unique strong solution $X$, see e.g. \cite[Theorem 34.7 and Corollary 35.3]{M1982}. By \cite[Corollary 3.3]{SS2010} $X$ is a Feller process. The properties of the process $X$ have been intensively studied in \cite{KRS2021, KR2020}.

Under assumptions {\bf (A0), (Z0), (V0)}, the Schr\"odinger operator
associated with the Feynman-Kac semigroup $\{T_t\}_{t\geq 0}$ is
$$
H=-\calL+V.
$$
On $C_c^\infty(\mathbb{R}^d)$, the generator of $\{T_t\}_{t\geq 0}$
acts as $\calL-V=-H$, where
$$
\calL f(x)
=
\frac{1}{2}\sum_{i=1}^d
\int_{\mathbb{R}}
\left[
f(x+a_i(x)w)+f(x-a_i(x)w)-2f(x)
\right]\nu(w)\,dw,
$$
and
$$
a_i(x)=(a_{1i}(x),\ldots,a_{di}(x))
$$
denotes the $i$th column of the matrix $A(x)$.

By $\Bb$ we denote the space of Borel bounded functions $f:\R^d\to \R$ with the supremum norm. By $\calB(\R^d)$ we denote the Borel sets in $\R^d$. 

First, we record the spectral framework in which the ground state is defined. In Section 3, using the support theorem of Kulyk \cite{K2023}, the strong Feller properties established in \cite{KR2020}, continuity of the laws of the trajectories, and the Lyapunov condition with the choice $W\equiv1$, we verify the assumptions of \cite[Theorem 9]{GLNW2026} and obtain compact-ergodicity of the Feynman-Kac semigroup. We then combine this result with the Perron-Frobenius theorem \cite[Theorem 7]{GLNW2026} to obtain the rank-one asymptotics and the simplicity of the principal eigenspace. This yields the following result. 
\begin{thm}
\label{existence}
Assume (A0), (Z0) and (V0) are satisfied. Let $X$ be a solution
of (\ref{main}) and $T_t: \, \Bb \to \Bb$ are given by (\ref{Feynman-Kac}).
Then for each $t > 0$ the Feynman-Kac operator $T_t$ is compact and there exist a constant $\lambda>0$ and a strictly positive function $\varphi\in C_b(\R^d)$ such that
$$
T_t\varphi=r(T_t)\varphi=e^{-\lambda t}\varphi,
\qquad t>0,
$$
where $r(T_t)$ is the spectral radius of $T_t$.
The eigenspace of $T_t$ associated with $r(T_t)$ is one-dimensional for every $t>0$. Moreover, there exists a probability measure $\rho$ on $\R^d$ satisfying $\int_{\R^d} \varphi(x) d\rho(x) = 1$, such that for any $A \in \calB(\R^d)$
$$
\lim_{t \to \infty} \left(\sup_{x \in \R^d} |e^{\lambda t} T_t(1_A)(x) - \varphi(x) \rho(A)| \right) = 0.
$$
For any nonempty open set $A \subset \R^d$ we have $\rho(A) > 0$.
\end{thm}

The main results of the paper are pointwise lower and upper bound estimates of ground states. Before stating them we need to introduce the following additional assumptions on the potential and on the process.

{\bf{Assumptions (V1).}}
The function $V$ satisfies (V0) and there exists a constant $C_* \ge 1$ such that for any $x \in \R^d$ and $y \in B(x,1)$ we have
$$
C_*^{-1} (V(x) + 1) \le (V(y) + 1) \le C_* (V(x) + 1).
$$

{\bf{Assumptions (V2).}}
The function $V$ satisfies (V1), $V$ is radial, and the function
$[0,\infty)\ni r\mapsto V(re_1)$ is nondecreasing.

{\bf{Assumptions (V3).}}
The function $V$ satisfies (V2) and we have
$$
\lim_{s \to \infty} \frac{V(s e_1)}{\log(s)} = \infty.
$$

{\bf{Assumptions (Z1).}}
The process $Z$ satisfies (Z0) but $\psi$ satisfies a stronger version of a weak upper scaling condition
$\operatorname{WUSC}(\beta,0,\overline{C})$ (instead of only $\operatorname{WUSC}(\beta,1,\overline{C})$).

Let $\varphi$ be the strictly positive eigenfunction whose existence is proved in Theorem \ref{existence}.

\begin{thm}
\label{ground_estimates}
Assume (A0), (Z0) and (V1) are satisfied. Then there exists a positive constant $c_1$ depending on $A$, $Z$ and $V$ such that for any $x \in \R^d$ we have
$$
\frac{\varphi(x)}{\|\varphi\|_\infty} \le  \frac{c_1}{V(x) + 1}.
$$
\end{thm}

\begin{thm}
\label{ground_estimates_log}
Assume (A0), (Z0) and (V3) are satisfied. Then there exists a positive constant $c_2$ depending on $A$, $Z$ and $V$ such that for any $x \in \R^d$ we have
$$
\frac{\varphi(x)}{\|\varphi\|_\infty} \le  \frac{c_2}{(V(x) + 1)(|x| + 1)^{1+\alpha}}.
$$
\end{thm}

\begin{thm}
\label{lower_ground_estimates}
Assume (A0), (Z0) and (V2) are satisfied. Then there exist positive constants $c_3$, $c_4$ depending on $A$, $Z$ and $V$ such that for any $x \in \R^d$ we have
$$
\frac{\varphi(x)}{\|\varphi\|_\infty} \ge  c_3 \left(\frac{1}{(V(x) + 1)(|x| + 1)}\right)^{c_4 (|x| + 1)}.
$$
\end{thm}

\begin{thm}
\label{lower_ground_estimates_WUSC}
Assume (A0), (Z1) and (V2) are satisfied. Then there exist positive constants $c_5$, $c_6$ depending on $A$, $Z$ and $V$ such that for any $x \in \R^d$ we have
$$
\frac{\varphi(x)}{\|\varphi\|_\infty} \ge  c_5 \left(\frac{1}{(V(x) + 1)(|x| + 1)^{\beta} \log(|x|+2)}\right)^{c_6
 (\log(|x| + 2))}.
$$
\end{thm}

The upper and lower bounds obtained above do not, in general, match. Our aim is to obtain estimates valid for a broad class of processes
with singular, state-dependent jump measures, rather than to determine the precise decay rate in each particular model. Assumption (Z0)
allows substantially different large-jump regimes, including polynomially decaying and truncated L\'evy densities. The lower bounds
are obtained by constructing chains of admissible jumps, with the number of steps in our construction increasing with the distance
from the origin. The stronger assumption (Z1) allows a more efficient construction and leads to the improved lower bound in
Theorem \ref{lower_ground_estimates_WUSC}. The extent to which these bounds can be sharpened, either under the present assumptions or
under additional assumptions on the L\'evy measure and the coefficient matrix, remains an open question.

Estimates of ground states for Feynman-Kac semigroups $T_t$ on $\R^d$ generated by Schr{\"o}dinger operators $H = -\Delta + V$ with confining potentials like $V(x) = |x|^{\beta}$ are classical results which may be found for example in \cite{D1989}. In  recent years there has been strong interest in Schr{\"o}dinger semigroups generated by $H = -K + V$ on $\R^d$, where $V$ is a confining potential and $K$ is a generator of a symmetric L{\'e}vy process in $\R^d$ with an absolutely continuous L{\'e}vy measure (and, more generally, the generator of a symmetric jump process with an absolutely continuous jump kernel) see e.g. \cite{KS2006, KK2010, KL2015, CW2016, KS2020}. In the paper \cite{KS2025} similar problems have been studied for a symmetric L{\'e}vy process in $\R^d$, whose L{\'e}vy measure is singular with respect to the Lebesgue measure on $\R^d$. In particular, in all these papers ground state estimates have been considered. None of the above papers concern Schr{\"o}dinger operators based on L{\'e}vy type operators, whose jump measure depends on the position and is singular with respect to the Lebesgue measure on $\R^d$ like the operator $\calL$.

Such L{\'e}vy type operators have been intensively studied in recent years from both analytic and probabilistic points of view. In the PDE literature they are often called nonlocal elliptic type operators. A typical example of such operators is the rectilinear $x$-dependent fractional Laplacian $\displaystyle \calL^{\text{rec}} = -\sum_{i = 1}^d \left(-\partial_{a_i(x)}^2\right)^{\alpha/2}$ (see page 115 in \cite{FR2024book}). The regularity theory of harmonic functions for operators $\calL^{\text{rec}}$ was initiated by Bass and Chen in \cite{BC2010}. In that work, H\"older continuity of harmonic functions was established, and it was shown that the Harnack inequality fails in this setting. Subsequent developments considered broader classes of $x$-dependent nonlocal elliptic operators, including operators with singular kernels. Within this more general framework, weak Harnack inequalities and H\"older regularity results were obtained in \cite{CK2020, DK2020}. In parallel, heat kernel estimates for such operators were studied extensively; see, for example, \cite{KSV2018, KKS2021, KKR2022, KKK2022, KKR2024} and the references therein. More recently, Schauder-type and Cordes-Nirenberg-type estimates for solutions of $x$-dependent nonlocal elliptic equations with singular kernels were proved in \cite{FR2024}, focusing on local regularity properties of solutions. These regularity and heat kernel results do not, however, provide the ground-state estimates for confining Schr\"odinger operators
considered in the present paper. A very nicely written book concerning the theory of nonlocal elliptic type operators is \cite{FR2024book}.  

The works most closely related to our spectral framework are \cite{KSch2025} and \cite{GLNW2026}. \cite{KSch2025} concerns in particular Schr{\"o}dinger semigroups generated by Schr{\"o}dinger operators based on L{\'e}vy type operators whose jump measure depends on the position. However, in order to apply their results some knowledge about the adjoint semigroups is needed. Since we were unable to obtain such results for the adjoint semigroups we decided to use \cite{GLNW2026}. The results from this last paper (which are based on ideas from \cite{W2004}, \cite{GNW2024}) are very well suited for our purposes (cf. Section 3). One should point out that neither \cite{KSch2025} nor \cite{GLNW2026} give estimates obtained in Theorems  \ref{ground_estimates}, \ref{ground_estimates_log}, \ref{lower_ground_estimates}, \ref{lower_ground_estimates_WUSC}. More recently, Batisse, Guillin, Nectoux and Wu in \cite{BGNW2026} established compactness and related spectral properties for killed kinetic Langevin processes driven by pure jump L{\'e}vy noise. These results concern different classes of L{\'e}vy-driven processes and killing mechanisms and do not cover the state-dependent multiplicative L{\'e}vy-type processes with confining potentials considered in Theorem \ref{existence}.

Earlier two-sided estimates for the densities of Feynman-Kac semigroups were obtained by Song for stable-like processes, by Wang for $\alpha$-stable-like processes without symmetry assumptions on either the underlying process or the perturbation, and by Knopova in a more general framework of non-symmetric strong Markov processes, including L\'evy-type examples \cite{S2006,W2008,K2015}.
These results concern estimates of Feynman-Kac kernels rather than pointwise estimates of ground states for confining potentials.
Very recently, Chen, Kaleta and Wang obtained global two-sided estimates of the heat kernel and the Green function for fractional Schr{\"o}dinger operators with confining potentials \cite{CKW2025}.

The rest of the paper is organized as follows. Section 2 introduces the notation and collects some facts that will be needed later. In Section 3, we establish Theorem \ref{existence} by verifying the assumptions of the compact-ergodic theorem of Guillin, Lu,
Nectoux and Wu. In Section 4, we first derive estimates of $\P^x(\tau_{B(x_0,r)}\leq t)$ and $\E^x(\exp(-a \tau_{B(x_0,r)}))$ using the classical maximal inequality for L{\'e}vy-type processes, and then use them to prove upper bound estimates of the ground state $\varphi$. In the next section we show lower bound estimates of $\varphi$. In the last section we present some examples of processes $X$, families of matrices $A(\cdot)$ and potentials $V$ satisfying the above assumptions.

\section{Preliminaries} We adopt the convention that constants denoted by $c$ (or $c_0, c_1, \ldots$) may change their value from one use to the next. On the other hand, constants denoted by $C$ (or $\underline{C}, \overline{C}, C_0, C_1, \ldots$) do not change their value from one use to the next.

First, we introduce the definition of {\it{ a weak lower scaling condition}} and {\it{ a weak upper scaling condition}} (cf. \cite{BGR2014}). Let $\varphi$ be a non-negative, non-zero function on $[0,\infty)$. We say that $\varphi$ satisfies {\it{a weak lower scaling condition}} \text{WLSC}($\alpha,\theta_1,\underline{C}$) if there are numbers $\alpha > 0$, $\theta_1 \ge 0$ and $\underline{C} > 0$ such that
$$
\varphi(\lambda \theta) \ge \underline{C} \lambda^{\alpha} \varphi(\theta), \quad \text{for} \quad \lambda \ge 1, \, \theta \ge \theta_1.
$$
We say that $\varphi$ satisfies {\it{a weak upper scaling condition}} WUSC($\beta,\theta_2,\overline{C}$) if there are numbers $\beta > 0$, $\theta_2 \ge 0$ and $\overline{C} > 0$ such that
$$
\varphi(\lambda \theta) \le \overline{C} \lambda^{\beta} \varphi(\theta), \quad \text{for} \quad \lambda \ge 1, \, \theta \ge \theta_2.
$$

Let $\E^x$ denote the expected value of the process $X$ starting from $x$ and $\Bb$ denote the set of all Borel bounded functions $f: \R^d \to \R$.

By \cite[Proposition 1.2]{KR2020} (cf. \cite{DF2013} and \cite[Theorem 4.22(vi), (113)]{KRS2021}) there exists a transition density $p(t,x,y)$ for the process $X_t$, that is, for any $t > 0$, $x \in \R^d$ and $f \in \Bb$ we have
$$
\E^x f(X_t) = \int_{\R^d} p(t,x,y) f(y) \, dy.
$$
The jump measure $\nu_x$ of the process $X$ is given by
\begin{equation*}
\nu_x(D) = \sum_{k=1}^d \int_{\R \setminus \{0\}} 1_D (x+uA(x)e_k) \nu (u) \, du,
\end{equation*}
for a Borel set $D \subset \R^d$, where $e_1, \ldots, e_d$ are the standard basis vectors in $\R^d$.

For any open set $U \subset \R^d$ denote $\tau_U = \inf\{t \ge 0: \, X_t \notin U\}$. 

Denote $B(x_0,r) = \{y \in \R^d: \, |y-x_0| < r\}$, where $r > 0$, $x_0 \in \R^d$.

By \cite[Proposition 1.2]{KR2020}, we may choose the transition
density $p(t,x,y)$ to be jointly lower semicontinuous, and hence
jointly Borel measurable, on
$(0,\infty)\times\R^d\times\R^d$.

\begin{lem}\label{killed-density-hunt}
Assume \emph{(A0)} and \emph{(Z0)}. Let $B\subset\R^d$ be a
bounded, open, nonempty set. For every fixed $x\in B$, there exists
a non-negative jointly Borel measurable function
$$
(0,\infty)\times B\ni(s,y)\longmapsto p_B(s,x,y)
$$
such that, for every $s>0$ and every $A\in\mathcal B(B)$,
$$
\P^x(X_s\in A,\,\tau_B>s)=\int_A p_B(s,x,y)\,dy.
$$
Moreover, for every fixed $s>0$ and Lebesgue-almost every $y\in B$,
$$
0\leq p_B(s,x,y)\leq p(s,x,y)
$$
and the Hunt formula holds
$$
p_B(s,x,y)=p(s,x,y)
-\E^x\!\left[p(s-\tau_B,X_{\tau_B},y);\,\tau_B<s\right].
$$
\end{lem}

\begin{proof}
Fix $x\in B$. For every $s>0$ and every Borel set $A\subset B$,
$$
0\leq\P^x(X_s\in A,\,\tau_B>s)
\leq\P^x(X_s\in A)=\int_A p(s,x,y)\,dy.
$$
The Radon-Nikodym theorem on $(B,\mathcal B(B))$, with Lebesgue
measure restricted to the Borel sets, gives, for each $s>0$, a
non-negative Borel density $\widehat p_B(s,x,\cdot)$ satisfying
$0\leq\widehat p_B(s,x,y)\leq p(s,x,y)$ for almost every $y\in B$.
We next construct versions of these densities which are jointly
Borel measurable in $(s,y)$.

Since $B$ is open and the paths of $X$ are right-continuous,
$X_{\tau_B}\in B^c$ on $\{\tau_B<\infty\}$. Hence
$\{X_s\in A,\,\tau_B=s\}=\emptyset$ for $A\subset B$, and
$$
\P^x(X_s\in A)
=\P^x(X_s\in A,\,\tau_B>s)
 +\P^x(X_s\in A,\,\tau_B<s).
$$
Put
$$
r_B(s,x,y)=\E^x\!\left[p(s-\tau_B,X_{\tau_B},y);\,\tau_B<s\right],
\qquad s>0,\ y\in B.
$$
Write $P_u(z,A)=\P^z(X_u\in A)$. By the strong Markov property at $\tau_B$,
\begin{align*}
\P^x(X_s\in A,\,\tau_B<s)
&=\E^x\!\left[P_{s-\tau_B}(X_{\tau_B},A);\,\tau_B<s\right]\\
&=\E^x\!\left[\int_A p(s-\tau_B,X_{\tau_B},y)\,dy;
\,\tau_B<s\right]\\
&=\int_A r_B(s,x,y)\,dy.
\end{align*}
Here the remaining time $s-\tau_B$ is positive on
$\{\tau_B<s\}$ and is $\mathcal F_{\tau_B}$-measurable.
Comparing densities shows that, for every fixed $s>0$,
$$
p(s,x,y)=\widehat p_B(s,x,y)+r_B(s,x,y)
\quad\text{for Lebesgue-almost every }y\in B.
$$
In particular, $0\leq r_B(s,x,y)\leq p(s,x,y)<\infty$ for
almost every $y\in B$, since $\int_{\R^d}p(s,x,y)\,dy=1$.

To verify joint measurability, define the random integrand explicitly by
$$
G(s,y,\omega)=
\begin{cases}
p(s-\tau_B(\omega),X_{\tau_B}(\omega),y),
    &\tau_B(\omega)<s,\\
0,  &\tau_B(\omega)\geq s.
\end{cases}
$$
The measurability of $\tau_B$ and $X_{\tau_B}$ on $\{\tau_B<\infty\}$, together with the joint Borel measurability of $p$, implies that $G$ is measurable with respect to the product of $\mathcal B((0,\infty)\times B)$ and the underlying probability space sigma-algebra. Integration with respect to $\P^x$ therefore shows that $(s,y)\mapsto r_B(s,x,y)$ is Borel measurable. Consequently, the set
$$
E_x=\{(s,y)\in(0,\infty)\times B: \, 0\leq r_B(s,x,y)\leq p(s,x,y)<\infty\}
$$
is Borel. Define
$$
p_B(s,x,y)=
\begin{cases}
p(s,x,y)-r_B(s,x,y), &(s,y)\in E_x,\\
0, &(s,y)\notin E_x.
\end{cases}
$$
This function is non-negative and jointly Borel measurable in $(s,y)$. For every fixed $s>0$, it agrees with $\widehat p_B(s,x,\cdot)$ for Lebesgue-almost every $y\in B$. Thus it is a density of the killed transition measure at every $s>0$ and satisfies the asserted bounds and Hunt's formula.
\end{proof}

If $B \subset \R^d, A \subset \R^d$ and $B$ is open, bounded and nonempty, $A$ is Borel and $\text{dist}(A,B)>0$, $0< t_1<t_2$, $x \in B$ we get from \cite{IW1962}
\begin{equation}\label{IkedaWatanabe}
	\P^x (X(\tau_B) \in A, t_1<\tau_B<t_2) = \int_B \int_{t_1}^{t_2} p_B(t,x,y) \int_A \, d\nu_y(z) dt dy.
\end{equation}

For $r > 0$ we put, like in \cite{KR2020},
\begin{equation}\label{def_h}
h(r) = \int_{\R} (1 \wedge (|x|^2 r^{-2})) \nu(x) \, dx,
\end{equation}

Let
$$
\psi^*(u)=\sup_{0\leq s\leq u}\psi(s), \qquad u\geq 0.
$$
Since $h$ is decreasing and $\psi^*$ is nondecreasing, we use the
following generalized inverses:
$$
h^{-1}(u)=\inf\{r>0:h(r)\leq u\},
\qquad
\psi^{-}(u)=\inf\{r\geq0:\psi^*(r)\geq u\},
\qquad u>0.
$$
For a one-dimensional symmetric L{\'e}vy process, the standard comparison between the Pruitt function and the maximal characteristic exponent (see \cite[Corollary 1]{G2014}) gives
$$
\frac{1}{24}h(r)\leq \psi^*(1/r)\leq 2h(r), \qquad r>0.
$$
On the other hand, the global weak lower scaling condition
$\psi\in\operatorname{WLSC}(\alpha,0,C)$ implies
$$
\psi^*(u)\leq C^{-1}\psi(u), \qquad u>0.
$$
Indeed, if $0<s\leq u$, then
$\psi(u)\geq C(u/s)^\alpha\psi(s)\geq C\psi(s)$, and we take the supremum over $s\leq u$.
Consequently, with $c_0 = C/24$, $C_0=2$, we have
\begin{equation}
	\label{eqiv}
	c_0 h(r)\leq \psi(1/r)\leq C_0 h(r),\qquad r>0.
\end{equation}
By the scaling properties of $\psi$ and (\ref{eqiv}), if
$$
C_1=\frac{C c_0}{C_0}=\frac{C^2}{48},
\qquad
C_2=\frac{\overline{C}C_0}{c_0}
=\frac{48\overline{C}}{C},
$$
then
\begin{equation}
	\label{h-scaling_l}
	C_1 {\lambda}^{-\alpha} h\left({\theta}\right) \le h\left(\lambda \theta\right),  \   \theta >0,\ 0<\lambda \le 1
\end{equation}
and
\begin{equation}
	\label{h-scaling_u}
	h\left(\lambda \theta\right) \le
	C_2 {\lambda}^{-\beta} h\left({\theta}\right), \  0<\theta \le 1,\ 0<\lambda \le 1.
\end{equation}

By \cite[(15) and Proposition 2]{BGR2014} and the scaling assumption on $\psi$, there exists a constant $\overline{C}_{\nu}>0$ such that
\begin{equation}\label{eq_szacowanie_miary}
	\nu(x) \leq \begin{cases}
		\frac{\overline{C}_{\nu}}{x^{1+\beta}}, & 0<x\leq 1, \\
		\frac{\overline{C}_{\nu}}{x^{1+\alpha}}, & x \geq 1.
	\end{cases}
\end{equation}
If in addition (Z1) holds, then \cite[Corollary 23]{BGR2014} gives
\begin{equation*}
	\nu(x) \approx \frac{\psi^* \left( \frac{1}{x} \right)}{x}, \quad x>0.
\end{equation*}
Consequently, by the global scaling assumption there exists a constant $\underline{C}_{\nu} > 0$ such that
\begin{equation}\label{eq_nu_est_lower}
	\nu(x) \geq \begin{cases}
		\frac{\underline{C}_{\nu}}{x^{1+\alpha}}, & 0<x\leq 1, \\
		\frac{\underline{C}_{\nu}}{x^{1+\beta}}, & x \geq 1.
	\end{cases}
\end{equation}

\section{Existence of a ground state}

In this section we prove Theorem \ref{existence} by verifying the assumptions of \cite[Theorem 9]{GLNW2026}. These assumptions are denoted \emph{$[SF1]$}, \emph{$[SF2]$}, \emph{$[Ti]$},  \emph{$[L_{yap}]$} and \emph{$[C_{\rm traj}]$}. In the notation of \cite{GLNW2026}, we take
$$
M=\V=\R^d.
$$
Thus there is no hard killing and the killed Feynman-Kac semigroup $Q_t^X$ considered in \cite{GLNW2026} coincides with the semigroup $T_t$ defined in \eqref{Feynman-Kac}, hence {$[SF1]$} and {$[SF2]$} are equivalent.  
We first establish the continuity, strong Feller and irreducibility properties needed below.

For $x\in\R^d$, we write $X^x=(X_t^x)_{t\geq 0}$ for the unique strong solution to \eqref{main} starting from $x$. When solutions with different initial points are compared, they are understood to be driven by the same process $Z$.

\begin{lem}\label{trajectory-continuity}
Assume that \emph{(A0)} and \emph{(Z0)} hold.  Let $(x_n)_{n\geq1}\subset\R^d$ be such that $x_n\to x\in\R^d$. Then for any  $T>0$
$$
\sup_{0\leq s\leq T}|X_s^{x_n}-X_s^x|\longrightarrow 0 \qquad\text{a.s.} 
$$
Moreover, if \emph{(V0)} holds, then
$$
\int_0^T V(X_s^{x_n})\,ds \longrightarrow \int_0^T V(X_s^x)\,ds \qquad\text{a.s.}
$$
and
$$
\int_0^T V(X_s^x)\,ds<\infty \qquad\text{a.s.}
$$
\end{lem}

\begin{proof}
We apply \cite[Chapter V, Theorem 37]{P2005}. In the notation of that theorem,
let a map $x\mapsto H^x$ from $\R^d$ to the space of $\R^d$-valued adapted c\`adl\`ag processes be defined as
$$
H_t^x=x,\qquad t\geq0,
$$
and, for an $\R^d$-valued adapted c\`adl\`ag process $Y$, define the matrix of operators $F=(F_j^i)_{1\leq i,j\leq d}$ by
$$
F_j^i(Y)_t=a_{ij}(Y_t),\qquad t\geq0.
$$
The equation considered in \cite[Chapter V, Theorem 37]{P2005} then becomes
$$
X_t^x=x+\int_0^t A(X_{s-}^x)\,dZ_s,
$$
which is precisely \eqref{main} with initial point $x$.

We verify the assumptions of the cited theorem. The process $Z$ is an $\R^d$-valued semimartingale with $Z_0=0$. Let $p>d$. For all $x,y\in\R^d$,
$$
\left(\E\sup_{t\geq0}|H_t^x-H_t^y|^p\right)^{1/p}=|x-y|.
$$
Thus the map $x\mapsto H^x$ is globally, and hence prelocally, Lipschitz continuous in the sense of \cite[Chapter V, Theorem 37]{P2005}. Moreover, by (\ref{Lipschitz}), each function $a_{ij}$ is globally Lipschitz. Hence it induces a process Lipschitz operator, which is in particular a functional Lipschitz operator in the terminology of \cite[Chapter V, pp. 256-257]{P2005}. Therefore all the assumptions of 
\cite[Chapter V, Theorem 37]{P2005} are satisfied.

It follows that there exists a version $X(t,\omega,x)$ of the stochastic flow such that, outside a single null set, the map
$$
x\longmapsto X(\cdot,\omega,x)
$$
from $\R^d$ into the space of $\R^d$-valued c\`adl\`ag functions is continuous in the topology of uniform convergence on compact time intervals. In view of pathwise uniqueness, we may and do choose the family $(X^x)_{x\in\R^d}$ to be this version. 
Consequently, if $x_n\to x$, then
\begin{equation}\label{ucp-initial-point}
 \sup_{0\leq s\leq T}|X_s^{x_n}-X_s^x|\longrightarrow0
 \qquad\text{a.s.}
\end{equation}

Finally, assume \emph{(V0)}. It follows from \eqref{ucp-initial-point} 
$$
\sup_n\sup_{0\leq s\leq T}|X_s^{x_n}|:= R<\infty \qquad\text{a.s.}
$$
Hence 
$$
\sup_n\sup_{0\leq s\leq T}V(X_s^{x_n})\le \sup_{|x|\le R} V(x) <\infty \qquad\text{a.s.}
$$
By continuity of $V$, \eqref{ucp-initial-point} and the bounded convergence theorem 
$$
\lim_{n\to \infty} \int_0^T V(X_s^{x_n})\,ds= \int_0^T V(X_s^x)\,ds\le TR<\infty \qquad\text{a.s.}
$$
\end{proof} 
		
\begin{cor} 
\label{cor-trajectory-continuity}
Assume all the asumptions of Lemma \ref{trajectory-continuity} hold. Then the condition \emph{$[C_{\rm traj}]$} of \cite[Theorem 9]{GLNW2026} and the conditions \emph{$[P_{t=s}]$}, \emph{$[IVS]$} of \cite[Theorem 10]{GLNW2026} are satisfied. All of this statments follow from the fact that almost sure convergence is stronger than convergence in probability and in distribution (in the Skorohod space). 
\end{cor}

\begin{lem}\label{fk-strong-feller}
Assume that \emph{(A0)}, \emph{(Z0)} and \emph{(V0)} hold. Then, for every $t>0$ and every $f\in\Bb$, the function $x \to T_tf(x) $ is continuous on $\R^d$. Consequently, conditions \emph{$[SF1]$} and \emph{$[SF2]$}  are satisfied. 
\end{lem}

\begin{proof}
We verify the assumptions of \cite[Theorem 10]{GLNW2026}. Let $U_t f(x) = \E^x f(X_t)$, $t\geq 0$, be the transition semigroup of the process $X$. Under \emph{(A0)} and \emph{(Z0)}, the components of the driving process are identically distributed, so the assumptions denoted by \emph{(Z1)} in \cite{KR2020} are satisfied. Hence \cite[Theorem 1.1]{KR2020} shows that, for every $t>0$, the operator $U_t$ maps bounded Borel functions into continuous functions. Thus condition \emph{$[SF0]$} of \cite[Theorem 10]{GLNW2026} is satisfied. Moreover, \cite[Proposition 1.2]{KR2020} yields the existence of a transition density of $X$; in particular, for every $t>0$ and every $x\in\R^d$, the law of $X_t^x$ is absolutely continuous with respect to Lebesgue measure. Hence condition \emph{$[De]$} of \cite[Theorem 10]{GLNW2026} is satisfied.

By Corollary \ref{cor-trajectory-continuity} 
 conditions \emph{$[P_{t=s}]$} and \emph{$[IVS]$} of \cite[Theorem 10]{GLNW2026} hold. 
We also note that the Feynman-Kac functional is well defined. Indeed, by Lemma
\ref{trajectory-continuity}  for every $t>0$, $ \displaystyle \int_0^t V(X_s^x)\,ds<\infty$, $\text{a.s.}$
Consequently all the assumptions needed for the first assertion of \cite[Theorem 10]{GLNW2026} are fulfilled, and we conclude that for every $t>0$ and $f\in\Bb$ the function
$$
 x\mapsto \E^x\left[f(X_t)
 \exp\left(-\int_0^t V(X_s)\,ds\right)\right]
 =T_tf(x)
$$
is continuous on $\R^d$. This proves condition \emph{$[SF1]$} which is equivalent to \emph{$[SF2]$} in the present setting.  The proof is complete.
\end{proof}

\begin{lem}\label{topological-irreducibility}
Assume that \emph{(A0)} and \emph{(Z0)} hold. Then, for every $t>0$, $x\in\R^d$, and every nonempty open set $O\subset\R^d$,
$$
 \P^x(X_t\in O)>0.
$$
If, in addition, \emph{(V0)} holds, then
$$
 T_t 1_O(x)
 =\E^x\left( 1_O(X_t)
 \exp\left(-\int_0^t V(X_s)\,ds\right)\right)>0.
$$
Consequently, condition \emph{$[Ti]$} 
 is satisfied.
\end{lem}

\begin{proof}
Let $\mu$ denote the L\'{e}vy measure of the $d$-dimensional process
$Z$. Since the coordinates of $Z$ are independent and identically
distributed,
$$
 \mu(B)=\sum_{j=1}^d\int_{\R} 1_B(ze_j)\nu(z)\,dz,
 \qquad B\in\mathcal B(\R^d),
$$
where $e_1,\ldots,e_d$ is the standard basis of $\R^d$.

We first check that \cite[Theorem 2.1]{K2023} applies to \eqref{main}.
In the notation of that paper, we take
$$
 b\equiv0,\qquad
 \sigma(x)=A(x),\qquad
 c(x,u)=A(x)u,\qquad
 r(x,u)\equiv0.
$$
Assumption $\mathbf H_1$ of \cite{K2023} follows from \emph{(A0)}, since $A$ is globally Lipschitz. Assumption $\mathbf H_2$ holds with the exponent $2>1$. Thus all the assumptions of \cite[Theorem 2.1]{K2023} are satisfied.

We next verify the cone condition in \cite[Example 2.5]{K2023}. By \emph{(Z0)}, $\nu$ is nonnegative, $\nu\in C^1(0,\eta_4)$ and
$\nu'(z)<0$ for $z\in(0,\eta_4)$. Consequently, $\nu(z)>0$ for $0<|z|<\eta_4$. Indeed, if $\nu(z_0)=0$ for some $z_0\in(0,\eta_4)$, then the strict decrease of $\nu$ would imply $\nu(z)<0$ for $z>z_0$ sufficiently close to $z_0$, which is impossible. 

Let $|\ell| = 1$. Then $|\ell_j|\geq d^{-1/2}$ for some $j\in\{1,\ldots,d\}$. Choosing the sign of $z$ so that $z\ell_j>0$, we obtain $(ze_j)\cdot\ell\geq d^{-1/2}|z|$. Moreover, for every $\varepsilon>0$, choose
$0<a<b<\min\{\varepsilon,\eta_4\}$ and let $I=(a,b)$ or $I=(-b,-a)$, according to the chosen sign. Then
$$
 \mu\big(\{ze_j:z\in I\}\big)
 =\int_I\nu(z)\,dz>0.
$$
It follows that the cone condition in \cite[Example 2.5]{K2023} holds, for instance, with $\theta=(2\sqrt d)^{-1}$.

Furthermore, \eqref{determinant} implies $\operatorname{rank}A(q)=d$ for $q\in\R^d$.
Therefore \cite[Example 2.5]{K2023} gives $S_T(x)=\R^d$ for $x\in\R^d$, $T>0$.
Consequently, by \cite[Theorem 2.1 and Section 2.3]{K2023}
$\supp\big(\operatorname{Law}(X_T^x)\big)=\R^d$.
Hence, for every nonempty open set $O\subset\R^d$, $\P^x(X_T\in O)>0$. This proves the first assertion.

Assume now that \emph{(V0)} holds. 
Then, by Lemma \ref{trajectory-continuity}, $$
 \int_0^T V(X_s^x)\,ds<\infty \qquad \text{a.s.},
$$
and therefore
$$
 \exp\left(-\int_0^T V(X_s^x)\,ds\right)>0
 \qquad \text{a.s.}
$$
Combining this with $\P^x(X_T\in O)>0$, we obtain
$$
 T_T 1_O(x) =\E^x\left[ 1_O(X_T)\exp\left(-\int_0^T V(X_s)\,ds\right)\right]>0.
$$
Since $x\in\R^d$, $T>0$ and the nonempty open set $O$ were arbitrary, condition \emph{$[Ti]$}  is satisfied.
\end{proof}

\begin{proof}[Proof of Theorem \ref{existence}]
We apply \cite[Theorem 9]{GLNW2026}. As specified at the beginning of this section, in the notation of \cite{GLNW2026} we take $M=\V=\R^d$, 
$Q_t^X=T_t^X=T_t$. We first verify that all assumptions of that theorem are satisfied.

By Corollary \ref{cor-trajectory-continuity}, condition \emph{$[C_{\rm traj}]$} holds. By Lemma \ref{fk-strong-feller}, conditions \emph{$[SF1]$} and \emph{$[SF2]$} are satisfied, while Lemma \ref{topological-irreducibility} gives condition \emph{$[Ti]$}. We also recall that the Feynman-Kac functional is well defined since  for every $x\in\R^d$ and $t>0$, 
$$
 \int_0^t V(X_s^x)\,ds<\infty
 \qquad \text{a.s.}
$$
Thus condition (1.27) in \cite{GLNW2026} is also satisfied. Moreover, as recalled in the Introduction, $X$ is a Feller process and hence a strong Markov process; its sample paths are c\`adl\`ag.

It remains to check the Lyapunov condition denoted by \emph{$[Lyap]$}. We take $W \equiv 1$. Let $\mathcal L$ denote the generator of the transition semigroup of $X$. The constant function $1$ belongs to the extended domain of $\mathcal L$ and $\mathcal LW = 0$. Fix $p>1$. For $n \ge 1$ put
$$
 K_n=\{x\in\R^d:V(x)\leq n\},
 \qquad r_n=pn,
 \qquad b_n=pn.
$$
By \emph{(V0)}, each $K_n$ is compact and the sequence $(K_n)$ is increasing. Since
$$
 \frac{\mathcal LW(x)}{W(x)}-pV(x)=-pV(x),
$$
we have, for $x\in K_n$,
$$
 -pV(x)\leq0=-r_n+b_n,
$$
whereas for $x\notin K_n$,
$$
 -pV(x)<-pn=-r_n.
$$
Consequently,
$$
 \frac{\mathcal LW(x)}{W(x)}-pV(x)
 \leq-r_n+b_n 1_{K_n}(x),
 \qquad x\in\R^d.
$$
Since $r_n\to\infty$, condition \emph{$[Lyap]$}  follows.

We may therefore apply \cite[Theorem 9]{GLNW2026}. Since $W^{1/p}\equiv1$, the semigroup $(T_t)_{t\geq0}$ is compact-ergodic on $\Bb$. In particular, by \cite[Definition 2]{GLNW2026}, for every $t>0$ the operator $T_t:\Bb\longrightarrow\Bb$ is compact. Moreover, there exist a probability measure $\rho$ on $\R^d$, a function $\varphi\in C_b(\R^d)$ and a number $\lambda\geq\inf_{\R^d}V$ such that
$\rho(\varphi)=1$, $\varphi>0\ \text{on }\R^d$ and for every $t \ge 0$
\begin{equation}\label{eigen-relations-prop}
 \rho T_t=e^{-\lambda t}\rho,
 \qquad
 T_t\varphi=e^{-\lambda t}\varphi,
 \qquad
 r(T_t)=e^{-\lambda t}.
\end{equation}
Furthermore, $\rho(O)>0$ for every nonempty open set $O\subset\R^d$.

We next show that in fact $\lambda>0$. In the present setting $\V = M = \R^d$, and the potential $V$ is nonconstant because $V(x)\to\infty$ as $|x|\to\infty$. Thus condition \emph{$[O2]$} in \cite[Theorem 9]{GLNW2026} is satisfied, and that theorem yields $\lambda > \inf_{\R^d}V$. Since $V\geq0$ by \emph{(V0)}, it follows that
\begin{equation}\label{lambda-positive}
 \lambda>0.
\end{equation}

It remains to prove the one-dimensionality of the eigenspace corresponding to $r(T_t)$ and the stated rank-one asymptotics. For this purpose we use the Perron-Frobenius type result recalled in \cite[Theorem 7]{GLNW2026}. We apply that theorem to $Q = T_1$ on the state space $\R^d$, with $W_\star\equiv1$. Its assumptions are satisfied as follows. By Lemma \ref{fk-strong-feller}, $T_k$ is strong Feller, hence Feller, for every integer $k \ge 1$. By Lemma \ref{topological-irreducibility}, $T_1$ is topologically irreducible. Also, for every $p>1$, 
$T_1 W_\star^p = T_1 1\leq 1 = W_\star^p$, because $V\geq0$. Finally, $T_1$ is compact, and hence its essential spectral radius is zero, while by (\ref{eigen-relations-prop}) and (\ref{lambda-positive}), $r(T_1)=e^{-\lambda} > 0$. Thus $T_1$ has the spectral gap required in \cite[Theorem 7]{GLNW2026}.

Let $(\mu,\widetilde\varphi)$ be the eigenmeasure-eigenfunction pair supplied by \cite[Theorem 7]{GLNW2026}, normalized by $\mu(\widetilde\varphi)=1$. We first identify this pair with $(\rho,\varphi)$. Since $\rho T_1=e^{-\lambda}\rho$
and $\rho(\widetilde\varphi)>0$ because $\widetilde\varphi>0$ on $\R^d$, assertion (a) of \cite[Theorem 7]{GLNW2026} implies that $\rho=c\mu$ for some constant $c$. As both $\rho$ and $\mu$ are probability measures, $c=1$, and therefore $\rho = \mu$.

We also have $T_1\varphi=e^{-\lambda}\varphi$ and $\mu(\varphi)=\rho(\varphi)=1$.
Hence assertion (b) of \cite[Theorem 7]{GLNW2026} gives $\varphi=c\widetilde\varphi$ for some constant $c$. Integrating with respect to $\mu$ and using $\mu(\varphi) = \mu(\widetilde\varphi)=1$, we obtain $c = 1$. Thus $(\mu,\widetilde\varphi)=(\rho,\varphi)$.
Consequently, Theorem 7 gives constants $c\geq1$ and $\vartheta\in(0,1)$ such that, for every $f\in\Bb$ and every integer $n\geq1$,
\begin{equation}\label{rank-one-integer}
 \left\|e^{\lambda n}T_nf-\varphi\,\rho(f)\right\|_\infty
 \leq c\vartheta^n\|f\|_\infty.
\end{equation}

We pass from integer times to arbitrary times. Let $t\geq1$ and write $t=n+s$ where $n=\lfloor t\rfloor$ and $s \in [0,1)$.
Using the semigroup property and \eqref{eigen-relations-prop} we get
$$ 
e^{\lambda t}T_t f-\varphi\rho(f) 
=e^{\lambda s}T_s\left(e^{\lambda n}T_nf\right)-\varphi\rho(f)
=e^{\lambda s}T_s \left(e^{\lambda n}T_nf-\varphi\rho(f)\right).
$$
Since $V\geq0$ we obtain $\|T_s\|_{\infty\to\infty} \le 1$ for $0\leq s\le 1$.
It follows from (\ref{rank-one-integer}) that
\begin{equation}
\label{rank-one-all-times}
 \left\|e^{\lambda t}T_tf-\varphi\rho(f)\right\|_\infty
 \leq e^\lambda c\vartheta^{\lfloor t\rfloor}\|f\|_\infty
 \rightarrow 0
 \qquad\text{as }t\to\infty.
\end{equation}
Taking $f= 1_A$, where $A\in\mathcal B(\R^d)$, gives
$$
 \lim_{t\to\infty}
 \sup_{x\in\R^d}
 \left|e^{\lambda t}T_t( 1_A)(x)-\varphi(x)\rho(A)\right|=0.
$$

Finally, fix $t_0 > 0$ and suppose that $f\in\Bb$ satisfies
$$
 T_{t_0}f=r(T_{t_0})f=e^{-\lambda t_0}f.
$$
Then, for every integer $n\geq1$ we get $e^{\lambda nt_0}T_{nt_0}f = f$.
On the other hand, letting $t=nt_0$ in \eqref{rank-one-all-times} yields
$e^{\lambda nt_0}T_{nt_0}f \rightarrow \varphi\rho(f)$ in $\|\cdot\|_\infty$.
Hence $f = \rho(f)\varphi$. Thus
$\ker\big(T_{t_0}-r(T_{t_0})I\big) = \operatorname{span}\{\varphi\}$.
Since $t_0>0$ was arbitrary, the eigenspace of $T_t$ corresponding to $r(T_t)$ is one-dimensional for every $t>0$.
\end{proof}

\section{Upper bound estimates of the ground state}

The proof of upper bound estimates of the ground state is based on the following consequence of the classical maximal inequality for L{\'e}vy-type processes.

\begin{prop}\label{prop_exit_time}
Assume (A0) and (Z0). There exists a constant $C_3=C_3(d)>0$ such that the following holds. For any $R>0$, put
\begin{equation}
\label{definition_C4}
C_4(R)= 2dC_3\, h\left(\frac{R}{2\sqrt d\,\eta_1}\right).
\end{equation}
Then for any $x_0\in\R^d$, $x\in B(x_0,R/2)$ and $t>0$,
\begin{equation}
\label{exit_probability}
\P^x\left(\tau_{B(x_0,R)}\leq t\right) \le C_4(R) t.
\end{equation}
Consequently, for any $a>0$,
\begin{equation}
\label{exit_laplace}
\E^x\left(e^{-a\tau_{B(x_0,R)}}\right)
\leq \frac{C_4(R)}{a}.
\end{equation}
\end{prop}

\begin{proof}
We use the classical maximal inequality for L{\'e}vy-type processes, which goes back to Schilling \cite{S1998}, see also \cite[Theorem 5.1]{BSW2013}. We use the formulation given in \cite[Lemma 3.2]{K2017}, where it is also noted that the deterministic-time version was already known from \cite[Theorem 5.1]{BSW2013}. In the form needed here, for every L{\'e}vy-type process with symbol $q$,
\begin{equation}
\label{maximal_inequality}
\P^x\left( \sup_{0\leq s\leq t}|X_s-x|>r \right)
\le C_3t \sup_{|y-x|\leq r} \sup_{|\xi|\leq r^{-1}} |q(y,\xi)|,
\qquad r,t>0, \, x \in \R^d,
\end{equation}
where the constant $C_3>0$ depends only on the dimension.

We first verify that \eqref{maximal_inequality} applies to the process $X$ considered here. By (A0), the matrix-valued function $A$ is bounded and globally Lipschitz continuous. By \cite[Corollary 3.3]{SS2010}, $X$ is a Feller process, while \cite[Theorem 3.5]{SS2010} gives
$C_c^\infty(\R^d)\subset D(\mathcal L)$, where $\mathcal L$ is its infinitesimal generator. Thus $X$ is a rich Feller process, and hence a L{\'e}vy-type process. Moreover, by \cite[Theorem 3.1]{SS2010}, its symbol is
\begin{equation}
\label{symbol_X}
q(y,\xi)=\Psi(A(y)^T\xi), \qquad y,\xi\in\R^d,
\end{equation}
where $\Psi$ is the characteristic exponent of the $d$-dimensional L{\'e}vy process $Z$.

Since the coordinates of $Z$ are independent and identically distributed and have characteristic exponent $\psi$, we get
$\Psi(\xi) = \sum_{j=1}^d\psi(\xi_j)$ for $\xi = (\xi_1,\ldots,\xi_d) \in \R^d$. By (\ref{symbol_X}) we obtain
\begin{equation}
\label{symbol_X_columns}
q(y,\xi) = \sum_{j=1}^d \psi(a_j(y)\cdot\xi).
\end{equation}

By (\ref{bounded}), $|a_j(y)| \leq \sqrt d\,\eta_1$, for $y\in\R^d$, and $j=1,\ldots,d$.
Therefore, if $|\xi|\leq r^{-1}$, then
$|a_j(y)\cdot\xi| \le \sqrt d\,\eta_1/r$. Using the definition of $\psi^*$, the symmetry of $\psi$, and the estimate
$\psi^*(1/s)\leq 2h(s)$ we obtain
\begin{equation}
\label{symbol_bound}
|q(y,\xi)| = q(y,\xi) =
\sum_{j=1}^d\psi(a_j(y)\cdot\xi)
\le d\,\psi^*\left(\frac{\sqrt d\,\eta_1}{r}\right)
\le 2d \, h\left(\frac{r}{\sqrt d\,\eta_1}\right).
\end{equation}
Consequently, \eqref{maximal_inequality} and \eqref{symbol_bound} give
\begin{equation}
\label{maximal_inequality_X}
\P^x\left(\sup_{0\leq s\leq t}|X_s-x|>r\right)
\le 2dC_3t\, h\left(\frac{r}{\sqrt d\,\eta_1}\right).
\end{equation}

Fix $x_0 \in \R^d$ and let $x \in B(x_0,R/2)$. We have
$\dist\left(x,B(x_0,R)^c\right) =R-|x-x_0| >  R/2$.

Therefore, if $X_0 = x$ we have
$$
\left\{\tau_{B(x_0,R)}\leq t\right\}
\subset
\left\{\sup_{0\leq s\leq t}|X_s-x|> R/2\right\}.
$$
Applying \eqref{maximal_inequality_X} with $r=R/2$, we obtain
$$
\P^x\left(\tau_{B(x_0,R)}\leq t\right)
\le 2dC_3t\,h\left(\frac{R}{2\sqrt d\,\eta_1}\right)
= C_4(R)t.
$$

It remains to prove \eqref{exit_laplace}. Put $\tau=\tau_{B(x_0,R)}$.

For $a>0$ we have
$$
e^{-a\tau} = a\int_0^\infty e^{-at}1_{\{\tau\leq t\}}\,dt.
$$
Hence, by (\ref{exit_probability}) we get
$$
\E^x(e^{-a\tau}) = a\int_0^\infty e^{-at}\P^x(\tau\leq t)\,dt 
\le C_4(R)a\int_0^\infty te^{-at}\,dt
= \frac{C_4(R)}{a}.
$$
\end{proof}

From now on, put
$$
C_4=C_4(1)=2dC_3\, h\left(\frac{1}{2\sqrt d\,\eta_1}\right).
$$

\begin{proof}[Proof of Theorem \ref{ground_estimates}]
First note that by Assumptions (V1) for any $y \in \R^d$ and $x, z \in B(y,1)$ we have
\begin{equation}
\label{comparison_z_y}
V(z) + 1 \ge C_*^{-1} (V(y) + 1) \ge C_*^{-2} (V(x) + 1).
\end{equation}
Fix $t > 0$, $x \in \R^d$ and $y \in B(x,1/2)$. We have
\begin{eqnarray*}
e^{-\lambda t}\varphi(x) &=&  \E^x \left( e^{-\int_0^t V(X_s) \, ds} \varphi(X_t) \right) \leq  \|\varphi\|_{\infty} \E^x \left( e^t e^{-\int_0^t (V(X_s) + 1) \, ds} \right)\\
&\leq& e^{t} \|\varphi\|_{\infty} \E^x \left( \exp \left( -\int_0^{\min\{t, \tau_{B(y,1)}\}} (V(X_s) + 1) \, ds \right) \right).
\end{eqnarray*}
By (\ref{comparison_z_y}) this is bounded from above by
\begin{eqnarray*}
&& e^{t} \|\varphi\|_{\infty} \E^x \left( \exp \left( -\min\{t, \tau_{B(y,1)}\}  C_*^{-2} (V(x) + 1) \right) \right)\\
&\leq& e^{t} \|\varphi\|_{\infty} \left(\E^x \left( \exp \left( -t  C_*^{-2} (V(x) + 1) \right) \right) 
+ \E^x \left( \exp \left( -\tau_{B(y,1)}  C_*^{-2} (V(x) + 1) \right) \right) \right).
\end{eqnarray*}
Using Proposition \ref{prop_exit_time} with $R=1$, this is bounded from above by
$$
e^{t} \|\varphi\|_{\infty}
\left(
\frac{C_*^2}{t (V(x) + 1)}
+
\frac{C_4 C_*^2}{V(x)+1}
\right),
$$
where $C_4=C_4(1)$ is the constant fixed above.
By taking $t=1$ we obtain
$$
\frac{\varphi(x)}{\|\varphi\|_\infty}
\leq
\frac{c_1}{V(x)+1},
$$
where one can take
$$
c_1=e^{\lambda+1}C_*^2(1+C_4).
$$
\end{proof}

We now turn to the proof of Theorem \ref{ground_estimates_log}. We first establish several auxiliary lemmas needed to estimate
$T_t 1_{\R^d}(x)$ from above. Throughout this part we assume (A0), (Z0) and (V3). Choose $N_0 \in \N$, $N_0\geq 3$, so large that
\begin{equation*}
	V(re_1)\geq 2C_*, \qquad \text{for any $r\geq N_0-3.$}
\end{equation*}
By (V1) and continuity,
\begin{equation*}
	V(re_1)+1\leq C_*\big(V((r-1)e_1)+1\big),
\end{equation*}
and hence, for $r\geq N_0-3$,
\begin{equation}\label{eq_V_z_dolu}
	V((r-1)e_1)\geq \frac{V(re_1)-(C_*-1)}{C_*}\geq \frac{1}{2C_*}V(re_1).
\end{equation}
Throughout the following definitions and lemmas, $N$ denotes an
integer such that $N\geq N_0$. 

\begin{defn}
	We define $\sigma_0 = 0$ and for $n \in \N$
	\begin{equation*}
		\sigma_n = \inf \{t> \sigma_{n-1}: |X_t-X_{\sigma_{n-1}}|\geq 1\}.
	\end{equation*}
	On the event $\{\sigma_{n-1}=\infty\}$, we set $\sigma_n=\infty$.
\end{defn}

\begin{defn}
	For $t>0$ we write
	\begin{equation*}
		\tilde{S} (N, 1, t) = \{X(\sigma_1) \in B(0, N), \sigma_1 < t\}
	\end{equation*}
	and for $t>0$, $l\in \N$, $l\geq 2$
	\begin{equation*}
		\tilde{S} (N, l, t) = \{X(\sigma_1) \notin B(0,N), \ldots, X(\sigma_{l-1}) \notin B(0,N), X(\sigma_l) \in B(0, N), \sigma_l < t \}.
	\end{equation*}
\end{defn}

The following definition is very similar, but the last step is to a ball with center $a$ and radius $1$.

\begin{defn}
	For $t>0$, $a\in \R^d$ such that $|a|\geq N$ we write
	\begin{equation*}
		S (a, 1, t) = \{X(\sigma_1) \in B(a, 1), \sigma_1 < t\}
	\end{equation*}
	and for $t>0$, $l\in \N$, $l\geq 2$
	\begin{equation*}
		S (a, l, t) = \{X(\sigma_1) \notin B(0,N), \ldots, X(\sigma_{l-1}) \notin B(0,N), X(\sigma_l) \in B(a, 1), \sigma_l < t \}.
	\end{equation*}
\end{defn}

The following definition concerns similar events, but now instead of emphasizing the last step, we keep track of the step that goes closest to zero.

\begin{defn}
	For $k\in \N, k \geq N, l \in \N, t>0, m\in \{0, \ldots, l\}$
	\begin{equation*}
		W(m,k,l,t) = \begin{multlined}[t] \{X(\sigma_0) \notin B(0,N), \ldots, X(\sigma_l) \notin B(0,N), \\ \min(|X(\sigma_0)|, \ldots, |X(\sigma_l)|) = |X(\sigma_m)|, k\leq |X(\sigma_m)|<k+1, \sigma_l <t\}.\end{multlined}
	\end{equation*}
\end{defn}

For $x\in \R^d$, $|x| \geq N$ we get
\begin{equation*}
	T_t 1_{\R^d} (x) \leq \begin{multlined}[t] \sum_{k=N}^{\infty} \sum_{l=1}^{\infty} \sum_{m=0}^l \E^x \left(W(m,k,l,t), \sigma_{l+1} \geq t, e^{-\int_0^t V(X_s) \, ds}\right) \\
		+\sum_{l=1}^{\infty} \E^x \left(\tilde{S}(N,l,t), e^{-\int_0^t V(X_s) \, ds} \right) 
		+ \E^x \left(\sigma_1 \geq t, e^{-\int_0^t V(X_s) \, ds} \right). \end{multlined}
\end{equation*}

For simplicity, denote $\tau = \tau_{B(x,1)}$.

\begin{lem}\label{lem_pstwo_z_gory}
	For $x, a \in \R^d$, $0 <t_1<t_2$ and $r >0$ such that $|x-a| > 2+r$, we get
	\begin{equation*}
		\P^x (X_{\tau} \in B(a, r), t_1 < \tau < t_2) \leq \frac{c(r) (t_2-t_1)}{|x-a|^{1+\alpha}}.
	\end{equation*}
\end{lem}

\begin{proof}
	From the Ikeda-Watanabe formula \eqref{IkedaWatanabe}, we have
	\begin{equation*}
		\P^x (X_{\tau} \in B(a, r), t_1 < \tau < t_2) = \int_{B(x,1)} \int_{t_1}^{t_2} p_{B(x,1)} (t,x,y) \int_{B(a,r)} \, d\nu_y(z) dtdy.
	\end{equation*}
	Note that if $y\in B(x,1)$, $u \in \R \setminus \{0\}$ and $y+ua_k(y) \in B(a,r)$, then $|ua_k(y)| = |y+ ua_k(y) - y| \geq |x-a| -1-r >1$. Since $|a_k(y)| \leq \sqrt{d}\eta_1 \leq d\eta_1$, if $1_{B(a,r)} (y+u a_k(y)) \neq 0$, we get $|u| \geq \frac{1}{d\eta_1}$. Note that $d\eta_1 \geq 1$. For $|u| \in (\frac{1}{d\eta_1},1]$
	\begin{equation*}
		\frac{1}{|u|^{1+\beta}} = \frac{1}{|u|^{1+\alpha}} \cdot \frac{1}{|u|^{\beta-\alpha}} \leq \frac{(d\eta_1)^{\beta-\alpha}}{|u|^{1+\alpha}}.
	\end{equation*}
	From \eqref{eq_szacowanie_miary}, for $u \in \R \setminus \{0\}$
	\begin{equation*}
		\nu (u) \leq \overline{C}_{\nu} (d\eta_1)^{\beta-\alpha} \cdot \frac{1}{|u|^{1+\alpha}}.
	\end{equation*}
	Hence we have
	\begin{equation*}
		\begin{split}
		\int_{\R^d} 1_{B(a,r)} (z) \, d\nu_y(z) &=  \sum_{k=1}^d \int_{\R} 1_{B(a,r)} (y+u a_k(y)) \nu (u) \, du \leq \sum_{k=1}^d \int_{\R} 1_{B(a,r)} (y+u a_k(y)) \frac{\overline{C}_{\nu}(d\eta_1)^{\beta - \alpha}}{|u|^{1+\alpha}} \, du.\end{split}
	\end{equation*}
	We substitute $v= u |a_k(y)|$ for the kth integral. We get
	\begin{equation*}
		\begin{split}
		&\sum_{k=1}^d \int_{\R} 1_{B(a,r)} \left(y+v \cdot \frac{a_k(y)}{|a_k(y)|} \right) \cdot \frac{\overline{C}_{\nu}(d\eta_1)^{\beta - \alpha}}{|v|^{1+\alpha}} \cdot \left(|a_k(y)|\right)^{1+\alpha} \cdot \frac{1}{|a_k(y)|}\, dv \\
		&\leq (d\eta_1)^{\alpha}  \sum_{k=1}^d \int_{\R} 1_{B(a,r)} \left(y+v \cdot \frac{a_k(y)}{|a_k(y)|} \right) \cdot \frac{\overline{C}_{\nu}(d\eta_1)^{\beta - \alpha}}{|v|^{1+\alpha}} \, dv.
		\end{split}
	\end{equation*}
	Now consider $|v| \leq |x-a|-1-r$. We have
	\begin{equation*}
		\left|y+v\frac{a_k(y)}{|a_k(y)|}-a\right| \geq ||y-a|-|v|| = |y-a|-|v| \geq |y-a| -|x-a| + 1 + r > r,
	\end{equation*}
	because $y\in B(x,1)$. Now, for $|v| \geq |x-a| + 1 + r$, we get
	\begin{equation*}
		\left|y+v\frac{a_k(y)}{|a_k(y)|}-a\right| \geq ||y-a|-|v|| = |v|-|y-a| \geq |x-a| + 1 + r -|y-a| > r.
	\end{equation*}
	So we only need to consider $|x-a|-1-r < |v| < |x-a|+1+r$. Thus
	\begin{equation*}
		\begin{split}
		\int_{\R^d} 1_{B(a,r)} (z) \, d\nu_y(z) &\leq d(d\eta_1)^{\alpha} \Bigg( \int_{|x-a|-1-r}^{|x-a|+1+r} \frac{\overline{C}_{\nu}(d\eta_1)^{\beta - \alpha}}{|v|^{1+\alpha}} \,dv + \int_{-|x-a|-1-r}^{-|x-a|+1+r} \frac{\overline{C}_{\nu}(d\eta_1)^{\beta - \alpha}}{|v|^{1+\alpha}} \,dv \Bigg) \\
		&\leq 2d\overline{C}_{\nu}(d\eta_1)^{\beta} \cdot 2(1+r) \frac{1}{(|x-a|-1-r)^{1+\alpha}} \leq \frac{c(r)}{|x-a|^{1+\alpha}}.
		\end{split}
	\end{equation*}
	So we get
	\begin{equation*}
		\begin{split}
		\int_{B(x,1)} \int_{t_1}^{t_2} & p_{B(x,1)} (t,x,y) \int_{B(a,r)} \, d\nu_y(z) dtdy \\
		&\leq \frac{c(r)}{|x-a|^{1+\alpha}} \int_{t_1}^{t_2} \int_{B(x,1)} p_{B(x,1)} (t,x,y) dtdy \leq \frac{c(r)(t_2-t_1)}{|x-a|^{1+\alpha}}.
		\end{split}
	\end{equation*}
\end{proof}

\begin{rem}\label{rem_pstwo_kula_zero}
	If we take $a=0$ and $r=N$ in Lemma \ref{lem_pstwo_z_gory}, then for $|x| > 2+N$ we get
	\begin{equation*}
		\P^x (X_{\tau} \in B(0, N), t_1 < \tau < t_2) \leq \frac{c(N) (t_2-t_1)}{|x|^{1+\alpha}}.
	\end{equation*}
\end{rem}

By Remark \ref{rem_pstwo_kula_zero}, for every $x \in \R^d$, $|x| > 2+N$ and $s > 0$
\begin{equation*}
	\P^x (X_{\tau} \in B(0,N), \tau = s) = 0.
\end{equation*}

Now let us estimate the event when we have one jump that goes directly to the ball centered at zero.

\begin{lem}\label{lem_jeden_skok}
	There exists a constant $C_5(t,N)>0$ such that, for every $x \in \R^d$, $|x|\geq N$,
	\begin{equation*}
		\E^x \left( \tilde{S}(N, 1, t), e^{-\int_0^{\sigma_1} V(X_s)\, ds} \right) \leq \frac{C_5(t, N)}{|x|^{1+\alpha} (V(x)+1)}.
	\end{equation*}
\end{lem}

\begin{proof}

	First take $|x| > N+2$. We have
	\begin{equation*}
	 \int_0^{\sigma_1} V(X_s) \, ds \geq \int_0^{\tau} V((|x|-1)e_1) \, ds = \tau V((|x|-1)e_1),
	\end{equation*}
	so
	\begin{equation*}
		\begin{split}
		\E^x &\left( \tilde{S}(N, 1, t), e^{-\int_0^{\sigma_1} V(X_s)\, ds} \right) \leq \E^x \left( X_{\tau} \in B(0, N), \tau <t, e^{-\tau V((|x|-1)e_1)} \right) \\
		&= \sum_{i=1}^{\infty} \E^x \left( X_{\tau} \in B(0, N), \frac{t}{i+1} \leq \tau < \frac{t}{i}, e^{-\tau V((|x|-1)e_1)} \right) \\
		&\leq \sum_{i=1}^{\infty} e^{-\frac{t}{i+1} V((|x|-1)e_1)}\P^x \left( X_{\tau} \in B(0, N), \frac{t}{i+1} \leq \tau < \frac{t}{i} \right).
		\end{split}
	\end{equation*}
	Using the result in Remark \ref{rem_pstwo_kula_zero}, Lemma 5.6 from \cite{KS2006}, \eqref{eq_V_z_dolu} and the fact that $V(x) \geq 1$, we estimate this from above by
	\begin{equation*}
		\sum_{i=1}^{\infty} e^{-\frac{t}{i+1} V((|x|-1)e_1)} \frac{c(N) \left( \frac{t}{i} - \frac{t}{i+1} \right)}{|x|^{1+\alpha}} \leq \frac{c_1(t, N)}{|x|^{1+\alpha} V((|x|-1)e_1)} \leq \frac{c_2(t, N)}{|x|^{1+\alpha} V(x)} \leq \frac{2c_2(t, N)}{|x|^{1+\alpha} (V(x)+1)}.
	\end{equation*}

	Now take $N\leq|x| \leq N+2$. We get
	\begin{equation*}
		\begin{split}
		\E^x&\left( \tilde{S}(N,1,t), e^{-\int_0^{\sigma_1} V(X_s)\, ds} \right) \leq \E^x\left( \tilde{S}(N,1,t), e^{-c\tau V(x)} \right) \leq \E^x \left( e^{-c\tau V(x)} \right) \\
		&\leq \frac{c_3}{V(x)} \leq \frac{c_3(N+2)^{1+\alpha}}{|x|^{1+\alpha} V(x)} = \frac{c_4(N)}{|x|^{1+\alpha}V(x)} \leq \frac{2c_4(N)}{|x|^{1+\alpha}(V(x)+1)},
		\end{split}
	\end{equation*}
	where the third inequality follows from Proposition \ref{prop_exit_time}.
	
	So finally we have
	\begin{equation*}
		\E^x \left( \tilde{S}(N, 1, t), e^{-\int_0^{\sigma_1} V(X_s)\, ds} \right) \leq \frac{C_5(t, N)}{|x|^{1+\alpha} (V(x)+1)}.
	\end{equation*}
\end{proof}

\begin{lem}\label{lem_jeden_skok_do_a}
	There exists a constant $C_6(t)>0$ such that, for every $x,a \in \R^d$, $|a| \geq N$ and $|x| \geq N$,
	\begin{equation*}
		\E^x \left( S(a, 1, t), e^{-\int_0^{\sigma_1} V(X_s)\, ds} \right) \leq \frac{C_6(t)}{(|x-a|+1)^{1+\alpha} (V(x)+1)}.
	\end{equation*}
\end{lem}

\begin{proof}
The proof is the same as that of Lemma \ref{lem_jeden_skok}, with $B(0,N)$ replaced by $B(a,1)$. For $|x-a|>3$, we use Lemma \ref{lem_pstwo_z_gory} with $r=1$ in place of Remark \ref{rem_pstwo_kula_zero}, and obtain
$$
\E^x\left(S(a,1,t), e^{-\int_0^{\sigma_1}V(X_s)\,ds}\right) \leq
\frac{c(t)}{|x-a|^{1+\alpha}(V(x)+1)}.
$$
If $|x-a|\leq3$, Proposition \ref{prop_exit_time} and $|x-a|+1\leq4$ give the required estimate directly. The resulting constant is independent of $x$ and $a$.	
\end{proof}

Now we want to estimate $\E^x \left( \tilde{S}(N, l, t), e^{-\int_0^t V(X_s)\, ds} \right)$ for $l\in \N$, $l\geq 2$. For $l\in\N$, put
\begin{equation*}
	f_l(x) = \E^x \left( \tilde{S}(N, l, t), e^{-\int_0^{\sigma_l} V(X_s)\, ds} \right).
\end{equation*}
By the standard measurability of a Feller Markov family, the functions $f_l$, $l\in\N$, are Borel measurable. We shall also use the following direct extension of \eqref{IkedaWatanabe}: under the assumptions of \eqref{IkedaWatanabe}, for every nonnegative Borel function $h$,
\begin{equation*}
	\E^x\left(h(X(\tau_B)), X(\tau_B)\in A, t_1<\tau_B<t_2\right)
	=\int_B\int_{t_1}^{t_2}p_B(s,x,y)\int_A h(z)\,d\nu_y(z)\,dsdy.
\end{equation*}
This follows from \eqref{IkedaWatanabe} by approximation with nonnegative simple functions.
We also define
\begin{equation*}
	v_k (y) := \frac{a_k(y)}{|a_k(y)|}, \quad k=1, \ldots, d
\end{equation*}
and
\begin{equation*}
	m(x, N) := \max \{V(Ne_1), \inf_{y \in \overline{B(x,1)}, u\in \R, k \in \{1, \ldots, d\} } V(|y+uv_k(y)|e_1)\}.
\end{equation*}
Heuristically, $m(x,N)$ keeps track of the point closest to zero, but not in $B(0,N)$, to which it is possible to get in one jump from the ball $B(x,1)$.

\begin{lem}\label{lem_woczek_do_zera}
	There exist constants $C_7(t,N)>0$, $C_8(t)>0$ and $C_9>0$ such that, for every $x \in \R^d$, $|x| \geq N$, $l \in \N$, $l \geq 2$,
	\begin{equation*}
		\E^x \left( \tilde{S}(N, l, t), e^{-\int_0^{\sigma_l} V(X_s)\, ds} \right) \leq C_7(t,N) \left( \frac{2\overline{C}_{\nu} C_8(t)C_9}{V(Ne_1)} \right)^{l-2} \cdot \frac{1}{m(x,N)|x|^{1+\alpha} (V(x)+1)}.
	\end{equation*}
\end{lem}

\begin{proof}
	The proof will be by induction on $l$. Let us first take $l=2$. We have, from the strong Markov property
	\begin{equation}\label{woczek2kroki_na_dwie_czesci}
		\E^x \left( \tilde{S}(N, 2, t), e^{-\int_0^{\sigma_2} V(X_s)\, ds} \right) \leq \begin{multlined}[t] \E^x \left( \tau < t, X_{\tau} \in B^c(x,2) \cap B^c(0,N), e^{-\int_0^{\tau} V(X_s) \, ds} f_1(X_{\tau}) \right) \\
		+\E^x \left( \tau < t, X_{\tau} \in B(x,2) \cap B^c(0,N), e^{-\int_0^{\tau} V(X_s) \, ds} f_1(X_{\tau}) \right).\end{multlined}
	\end{equation}
	First, we focus on the first part of \eqref{woczek2kroki_na_dwie_czesci}. We estimate it from above by
	\begin{equation*}
		\sum_{i=1}^{\infty} \E^x \left( \frac{t}{i+1} \leq \tau < \frac{t}{i}, X_{\tau} \in B^c(x,2)\cap B^c(0,N), e^{-\int_0^{\tau} V(X_s) \, ds} f_1(X_{\tau}) \right).
	\end{equation*}
	Now we use the results in Lemma \ref{lem_jeden_skok} and the Ikeda-Watanabe formula \eqref{IkedaWatanabe}. For $0<t_1<t_2$ we have
	\begin{equation}\label{pomocnicza_woczek2kroki}
		\begin{split}
			\E^x &\left( t_1 \leq \tau < t_2, X_{\tau} \in B^c(x,2)\cap B^c(0,N), e^{-\int_0^{\tau} V(X_s) \, ds} f_1(X_{\tau}) \right) \\
			&\leq e^{-c_1t_1 V(x)} \E^x \left( t_1 \leq \tau < t_2, X_{\tau} \in B^c(x,2)\cap B^c(0,N), f_1(X_{\tau}) \right) \\
			&= e^{-c_1t_1 V(x)} \int_{B(x,1)} \int_{t_1}^{t_2} p_{B(x,1)} (s,x,y) \, ds \int_{B^c(x,2)\cap B^c(0,N)} f_1(z) \, d\nu_y(z) dy.
		\end{split}
	\end{equation}
	In order to estimate $\int_{B^c(x,2)\cap B^c(0,N)} f_1(z) \, d\nu_y(z)$ from above, we use the same substitution as in Lemma \ref{lem_pstwo_z_gory}. The integrals corresponding to the possible directions and to both signs of the jump parameter are treated in the same way and their number is $2d$. For fixed $k$, we write $(a,b) := \{u \in \R: y+uv_k(y) \in B(0,N)\}$. This set is either an interval or the empty set. For $u \in [1, \infty) \setminus (a,b)$, we have $|y+uv_k(y)| \geq N$. Since $N \geq 1$
	\begin{equation*}
		|y+uv_k(y)| \geq \frac{1}{2} (|y+uv_k(y)|+1) \geq \frac{1}{2} (||y|-u|+1).
	\end{equation*}
	Moreover, by Lemma \ref{lem_jeden_skok} and the definition of $m(x,N)$
	\begin{equation*}
		f_1(y+uv_k(y)) \leq \frac{C_5(t, N)}{|y+uv_k(y)|^{1+\alpha} (V(y+uv_k(y))+1)} \leq \frac{c_1(t, N)}{(||y|-u|+1)^{1+\alpha} m(x, N)}.
	\end{equation*}
	Consequently,
	\begin{equation*}
		\int_{[1,\infty) \setminus (a,b)} f_1(y+uv_k(y)) \frac{\overline{C}_{\nu}}{u^{1+\alpha}} \, du \leq \frac{c_2(t,N)}{m(x, N)} \int_1^{\infty} \frac{1}{(||y|-u|+1)^{1+\alpha} u^{1+\alpha}} \, du.
	\end{equation*}
	We have
	\begin{equation*}
		\begin{multlined}[t]
		\int_1^{\infty} \frac{1}{(||y|-u|+1)^{1+\alpha} |u|^{1+\alpha}} \, du = \sum_{n=1}^{\lfloor |y| \rfloor - 1} \int_n^{n+1} \frac{1}{(||y|-u|+1)^{1+\alpha} |u|^{1+\alpha}} \, du \\
			+ \int_{\lfloor |y| \rfloor}^{\lfloor |y| \rfloor +1} \frac{1}{(||y|-u|+1)^{1+\alpha} |u|^{1+\alpha}} \, du + \sum_{n=\lfloor |y| \rfloor +1}^{\infty} \int_n^{n+1} \frac{1}{(||y|-u|+1)^{1+\alpha} |u|^{1+\alpha}} \, du. \end{multlined}
	\end{equation*}
	Now we estimate each integral separately and get
	\begin{equation*}
		\begin{split}
			&\sum_{n=1}^{\lfloor |y| \rfloor - 1} \frac{1}{(|y|-n)^{1+\alpha}n^{1+\alpha}} + \frac{c_3}{\lfloor |y| \rfloor ^{1+\alpha}} + \sum_{n=\lfloor |y| \rfloor +1}^{\infty} \frac{1}{(n-|y|+1)^{1+\alpha}n^{1+\alpha}} \\
			&\leq \sum_{n=1}^{\lfloor |y| \rfloor - 1} \frac{c_4}{(|n-|y||+1)^{1+\alpha}n^{1+\alpha}} + \frac{c_4}{(|\lfloor |y| \rfloor -|y||+1) ^{1+\alpha}\lfloor |y| \rfloor^{1+\alpha}} + \sum_{n=\lfloor |y| \rfloor +1}^{\infty} \frac{1}{(n-|y|+1)^{1+\alpha}n^{1+\alpha}} \\
			&\leq c_5 \sum_{n=1}^{\infty} \frac{1}{(|n-|y||+1)^{1+\alpha}n^{1+\alpha}} \leq \frac{c_6}{(|y|+1)^{1+\alpha}} \leq \frac{c_7}{|x|^{1+\alpha}},
		\end{split}
	\end{equation*}
	where the last line follows from Lemma 2.5 \cite{KS2025}.
	
	Hence we may estimate \eqref{pomocnicza_woczek2kroki} from above by
	\begin{equation*}
		e^{-c_1t_1V(x)} \cdot \frac{c_8(t,N)}{m(x, N)|x|^{1+\alpha}} \int_{B(x,1)} \int_{t_1}^{t_2} p_{B(x,1)} (s,x,y) \, dsdy \leq e^{-c_1t_1V(x)} \cdot \frac{c_8(t,N)(t_2-t_1)}{m(x, N)|x|^{1+\alpha}}.
	\end{equation*}
	
	So the first term on the right-hand side of \eqref{woczek2kroki_na_dwie_czesci} is bounded from above by
	\begin{equation*}
		\begin{split}
		\sum_{i=1}^{\infty} e^{-c_1\frac{t}{i+1}V(x)} \cdot \frac{c_8(t,N)}{m(x, N)|x|^{1+\alpha}} \left( \frac{t}{i} - \frac{t}{i+1} \right) &\leq \frac{c_9 (t,N)}{m(x,N) |x|^{1+\alpha} V(x)} \\
		&\leq \frac{2c_9 (t,N)}{m(x,N) |x|^{1+\alpha} (V(x)+1)},
		\end{split}
	\end{equation*}
	where we again use the estimate from Lemma 5.6 \cite{KS2006}.
	
	Take the second part of \eqref{woczek2kroki_na_dwie_czesci}. By Lemma \ref{lem_jeden_skok}, we estimate it from above by
	\begin{equation*}
		\begin{split}
		\E^x &\left( X_{\tau} \in B(x,2) \cap B^c(0,N), e^{-\int_0^{\tau}V(X_s)\, ds} \cdot \frac{C_5(t,N)}{|X_{\tau}|^{1+\alpha} (V(X_{\tau})+1)} \right) \\
		&\leq \frac{C_5(t,N)c_{10}}{|x|^{1+\alpha} m(x,N)} \E^x \left( e^{-c\tau V(x)} \right) \leq \frac{C_5(t,N)c_{10}}{|x|^{1+\alpha} m(x,N)} \cdot \frac{c_{11}}{V(x)},
		\end{split}
	\end{equation*}
	for the last inequality, we use Proposition \ref{prop_exit_time}.
	
	Thus
	\begin{equation*}
		\E^x \left( \tilde{S} (N, 2, t), e^{-\int_0^{\sigma_2} V(X_s) \, ds}\right) \leq \frac{C_7 (t,N)}{m(x,N) |x|^{1+\alpha} (V(x)+1)}
	\end{equation*}
	and the Lemma is true for $l=2$.
	
	Now assume
	\begin{equation*}
		f_l (x) \leq C_7(t,N) \left( \frac{2\overline{C}_{\nu} C_8(t)C_9}{V(Ne_1)} \right)^{l-2} \cdot \frac{1}{m(x,N)|x|^{1+\alpha} (V(x)+1)}
	\end{equation*}
	for some $l$ and consider $l+1$. Similarly as before, we have from the strong Markov property
	\begin{equation}\label{woczek_l_krokow_rozbicie_na_dwa}
		\begin{split}
		\E^x & \left( \tilde{S} (N, l+1, t), e^{-\int_0^{\sigma_{l+1}} V(X_s) \, ds} \right) \\
		&\leq \begin{multlined}[t]\E^x \left( \tau < t, X_{\tau} \in B^c(x,2)\cap B^c(0,N), e^{-\int_0^{\tau} V(X_s) \, ds} \E^{X_{\tau}} \left( \tilde{S} (N, l, t), e^{-\int_0^{\sigma_l} V(X_s) \, ds} \right) \right) \\
			+ \E^x \left( \tau < t, X_{\tau} \in B(x,2)\cap B^c(0,N), e^{-\int_0^{\tau} V(X_s) \, ds} \E^{X_{\tau}} \left( \tilde{S} (N, l, t), e^{-\int_0^{\sigma_l} V(X_s) \, ds} \right) \right) \end{multlined}
		\end{split}
	\end{equation}
	Similarly as before, we consider the first part of \eqref{woczek_l_krokow_rozbicie_na_dwa}. We estimate it from above
	\begin{equation*}
		\sum_{i=1}^{\infty} e^{-c_1 \frac{t}{i+1} V(x)} \E^x \left( \frac{t}{i+1} \leq \tau < \frac{t}{i}, X_{\tau} \in B^c(x,2)\cap B^c(0,N), f_l(X_{\tau}) \right).
	\end{equation*}
	From the Ikeda-Watanabe formula \eqref{IkedaWatanabe}
	\begin{equation*}
		\begin{split}
			\E^x &\left( t_1 \leq \tau < t_2, X_{\tau} \in B^c(x,2)\cap B^c(0,N), f_l(X_{\tau}) \right) \\
			&= \int_{B(x,1)} \int_{t_1}^{t_2} p_{B(x,1)} (s,x,y) \, ds \int_{B^c(x,2)\cap B^c(0,N)} f_l(z) \, d\nu_y(z) dy.
		\end{split}
	\end{equation*}
	Again, in order to estimate $\int_{B^c(x,2)} f_l(z) \, d\nu_y(z)$ from above, we use the same substitution as in Lemma \ref{lem_pstwo_z_gory}. The integrals corresponding to the possible directions and to both signs of the jump parameter are treated in the same way and their number is $2d$. For fixed $k$, we write $(a,b) := \{u \in \R: y+uv_k(y) \in B(0,N)\}$. This set is either an interval or the empty set. For $u \in [1, \infty) \setminus (a,b)$, we have $|y+uv_k(y)| \geq N$. Since $N \geq 1$
	\begin{equation*}
		|y+uv_k(y)| \geq \frac{1}{2} (|y+uv_k(y)|+1) \geq \frac{1}{2} (||y|-u|+1).
	\end{equation*}
	Moreover, by the induction hypothesis and the definition of $m(x,N)$
	\begin{equation*}
		\begin{split}
		f_l&(y+uv_k(y)) \leq C_7(t,N) \left( \frac{2\overline{C}_{\nu} C_8(t)C_9}{V(Ne_1)} \right)^{l-2} \cdot \frac{1}{m(y+uv_k(y), N)|y+uv_k(y)|^{1+\alpha} (V(y+uv_k(y))+1)} \\
		&\leq C_7(t,N) \left( \frac{2\overline{C}_{\nu} C_8(t)C_9}{V(Ne_1)} \right)^{l-2}		\cdot \frac{2^{1+\alpha}}{V(Ne_1)(||y|-u|+1)^{1+\alpha} m(x,N)}.
		\end{split}
	\end{equation*}
	Consequently,
	\begin{equation*}
		\begin{split}
			\int_{[1, \infty) \setminus (a,b)} & f_l (y+uv_k(y)) \frac{\overline{C}_{\nu}}{|u|^{1+\alpha}} \, du \leq \begin{multlined}[t] C_7(t,N) \left( \frac{2\overline{C}_{\nu} C_8(t)C_9}{V(Ne_1)} \right)^{l-2} \cdot \frac{2^{1+\alpha}\overline{C}_{\nu}}{V(Ne_1)m(x,N)} \\
				 \cdot \int_1^{\infty} \frac{1}{(||y|-u|+1)^{1+\alpha} u^{1+\alpha}} \, du \end{multlined}\\
			&\leq C_7(t,N) \left( \frac{\overline{C}_{\nu}}{V(Ne_1)} \right)^{l-1} \cdot (2C_8(t)C_9)^{l-2} \cdot \frac{c_{12}}{m(x,N)|x|^{1+\alpha}}.
		\end{split}
	\end{equation*}
	The last integral is estimated in the same way as in the base case $l=2$.
	
	Hence we estimate the first part of \eqref{woczek_l_krokow_rozbicie_na_dwa}
	\begin{equation*}
		\begin{split}
			\sum_{i=1}^{\infty} &e^{-c_1 \frac{t}{i+1} V(x)} C_7(t,N) \left( \frac{\overline{C}_{\nu}}{V(Ne_1)} \right)^{l-1} \cdot (2C_8(t)C_9)^{l-2} \cdot \frac{c_{12}}{m(x,N)|x|^{1+\alpha}} \cdot \left( \frac{t}{i} - \frac{t}{i+1} \right) \\
			&\leq C_7(t,N) \left( \frac{\overline{C}_{\nu} C_8(t)}{V(Ne_1)} \right)^{l-1} \cdot (2C_9)^{l-2} \frac{1}{m(x,N)|x|^{1+\alpha} (V(x)+1)}.
		\end{split}
	\end{equation*}
	
	Now take the second part of \eqref{woczek_l_krokow_rozbicie_na_dwa}. By the induction hypothesis, we estimate
	\begin{equation*}
		\begin{split}
		\E^x &\bigg( \begin{multlined}[t] \tau <t, X_{\tau} \in B(x,2) \cap B^c(0,N), e^{-\int_0^{\tau} V(X_s)\, ds} \\
			\cdot C_7(t,N) \cdot \left( \frac{2\overline{C}_{\nu} C_8(t) C_9}{V(Ne_1)} \right)^{l-2} \cdot \frac{1}{|X_{\tau}|^{1+\alpha} m(X_{\tau}, N) (V(X_{\tau})+1)}\bigg) \end{multlined} \\
		&\leq \begin{multlined}[t]C_7(t,N) \cdot \left( \frac{2\overline{C}_{\nu} C_8(t) C_9}{V(Ne_1)} \right)^{l-2} \cdot \frac{c_{13}}{|x|^{1+\alpha} V(Ne_1) m(x,N)} \\
			\cdot \E^x \left( \tau <t, X_{\tau} \in B(x,2) \cap B^c(0,N), e^{-\int_0^{\tau} V(X_s)\, ds} \right) \end{multlined}
		\end{split}
	\end{equation*}
	and then we bound this from above by
	\begin{equation*}
		\begin{split}
		C_7(t,N) &\cdot \left( \frac{2\overline{C}_{\nu} C_8(t) C_9}{V(Ne_1)} \right)^{l-2} \cdot \frac{c_{13}}{|x|^{1+\alpha} V(Ne_1) m(x,N)} \cdot \E^x \left(e^{-c\tau V(x)} \right) \\
		&\leq C_7(t,N) \cdot \left( \frac{2\overline{C}_{\nu} C_8(t) C_9}{V(Ne_1)} \right)^{l-2} \cdot \frac{C_9}{|x|^{1+\alpha} V(Ne_1) m(x,N) (V(x)+1)}.
		\end{split}
	\end{equation*}
	We may assume $\overline{C}_{\nu} C_8(t) \geq 1$ and $C_9 \geq 1$. Combining this with the previous result, we get
	\begin{equation*}
		\begin{split}
		\E^x & \left( \tilde{S} (N, l+1, t), e^{-\int_0^{\sigma_{l+1}} V(X_s) \, ds} \right) \leq C_7(t,N) \left( \frac{\overline{C}_{\nu} C_8(t)}{V(Ne_1)} \right)^{l-1} \cdot (2C_9)^{l-2} \frac{1}{m(x,N)|x|^{1+\alpha} (V(x)+1)} \\
		&+ C_7(t,N) \cdot \left( \frac{ C_9}{V(Ne_1)} \right)^{l-1} \cdot (2\overline{C}_{\nu} C_8(t))^{l-2}\cdot \frac{1}{|x|^{1+\alpha} m(x,N) (V(x)+1)} \\
		&\leq C_7(t,N) \cdot \left( \frac{2\overline{C}_{\nu} C_8(t) C_9}{V(Ne_1)} \right)^{l-1}\cdot \frac{1}{|x|^{1+\alpha} m(x,N) (V(x)+1)}
		\end{split}
	\end{equation*}
\end{proof}

\begin{lem}\label{lem_woczek_do_a}
	There exists a constant $C_{10}(t)>0$ such that, for every $x \in \R^d$, $a \in \R^d$, $|x|, |a| \geq N$, $l \in \N$, $l \geq 2$,
	\begin{equation*}
		\E^x \left( S(a, l, t), e^{-\int_0^{\sigma_l} V(X_s)\, ds} \right) \leq C_{10}(t) \left( \frac{2\overline{C}_{\nu} C_8(t)C_9}{V(Ne_1)} \right)^{l-2} \cdot \frac{1}{m(x,N)(|x-a|+1)^{1+\alpha} (V(x)+1)}.
	\end{equation*}
\end{lem}
\begin{proof}
For fixed $a\in\R^d$ and $l\in\N$, put
$$
g_l(x,a) = \E^x\left(S(a,l,t),e^{-\int_0^{\sigma_l}V(X_s)\,ds}\right).
$$
As in the case of $f_l$, the function $g_l(\cdot,a)$ is Borel measurable. We repeat the induction used in the proof of Lemma \ref{lem_woczek_do_zera}, replacing $f_l$ by $g_l(\cdot,a)$ and using Lemma \ref{lem_jeden_skok_do_a} in the base case. The only modification concerns the convolution estimate. Uniformly in $a\in\R^d$ and $y\in\R^d$,
$$
\int_1^\infty \frac{du}{(||y-a|-u|+1)^{1+\alpha}u^{1+\alpha}}\leq
\frac{c}{(|y-a|+1)^{1+\alpha}}.
$$
For $|y-a|>2$, this follows from Lemma 2.5 in \cite{KS2025}, exactly as in the proof of Lemma \ref{lem_woczek_do_zera}. For $|y-a|\leq2$, the left-hand side is bounded by $\int_1^\infty u^{-1-\alpha}\,du=1/\alpha$. Since $y\in B(x,1)$,
$$
\frac{1}{(|y-a|+1)^{1+\alpha}} \leq \frac{2^{1+\alpha}}{(|x-a|+1)^{1+\alpha}}.
$$
The remaining estimates and the induction step are identical to those in Lemma \ref{lem_woczek_do_zera}.
\end{proof}

Put $C_{11}:=2C_*C_4$. Let $C_{12}=C_{12}(d)>0$ be such that, for every $k\geq1$, the set $B(0,k+1)\setminus B(0,k)$ can be covered by at most $C_{12}k^{d-1}$ balls of radius $1$, and put $C_{13}:=2^{1+\alpha}C_{12}$.

\begin{lem}\label{lem_szacowanieW}
	Assume $x \in \R^d$, $k \in \N$, $|x| \geq  k \geq N$, $l \in \N$, $l \geq 2$.
	\begin{enumerate}
		\item For $2 \leq m \leq l$ we have
		\begin{equation*}
		\E^x \left( W(m, k, l, t), e^{-\int_0^{\sigma_l} V(X_s)\, ds} \right)
		\begin{multlined}[t] \leq C_{10}(t) \left( \frac{2\overline{C}_{\nu} C_8(t) C_9}{V(Ne_1)} \right)^{m-2} \cdot \left( \frac{C_{11}}{V(Ne_1)} \right)^{l-m} \\ 
		 \cdot \frac{C_{13} k^{d-1}}{m(x,N)(|x|-k+1)^{1+\alpha} (V(x)+1)}.
		\end{multlined}
		\end{equation*}
		\item For $m=1$ we have
		\begin{equation*}
		\E^x \left( W(1, k, l, t), e^{-\int_0^{\sigma_l} V(X_s)\, ds} \right) \leq \frac{C_{11}^{l-1}}{V(Ne_1)^{l-2}} \cdot \frac{C_6(t) C_{13} k^{d-1}}{m(x,N)(|x|-k+1)^{1+\alpha} (V(x)+1)}
		\end{equation*}
		and
		\begin{equation*}
		\E^x \left( W(1, k, 1, t), e^{-\int_0^{\sigma_1} V(X_s)\, ds} \right) \leq \frac{C_6(t) C_{13}k^{d-1}}{(|x|-k+1)^{1+\alpha} (V(x)+1)}.
		\end{equation*}
		\item For $m=0$ we have
		\begin{equation*}
		\E^x \left( W(0, k, l, t), e^{-\int_0^{\sigma_l} V(X_s)\, ds} \right) \leq \frac{ C_{11}^{l}}{V(Ne_1)^{l-2}} \cdot \frac{2^{2+\alpha}}{m(x,N)(|x|-k+1)^{1+\alpha} (V(x)+1)}
		\end{equation*}
		and
		\begin{equation*}
		\E^x \left( W(0, k, 1, t), e^{-\int_0^{\sigma_1} V(X_s)\, ds} \right) \leq \frac{2^{2+\alpha} C_{11}}{(|x|-k+1)^{1+\alpha} (V(x)+1)}.
		\end{equation*}
	\end{enumerate}
	
\end{lem}

\begin{proof}
	Let us introduce the notation
	\begin{equation*}
	H_{m,k,l} (x) = \E^x \left(W(m,k,l,t), e^{-\int_0^{\sigma_l} V (X_s) \, ds} \right).
	\end{equation*}
	
	First we estimate
	\begin{equation*}
	\E^a \left( X(\sigma_1) \in B^c(0,k), e^{-\int_0^{\sigma_1} V(X_s) \, ds} \right)
	\end{equation*}
	for $|a| \geq N$. We have
	\begin{equation*}
	\int_0^{\sigma_1} V(X_s) \, ds \geq \sigma_1 V((|a|-1)e_1) \geq \frac{1}{2C_*} \sigma_1 V(a).
	\end{equation*}
	So from Proposition \ref{prop_exit_time}
	\begin{equation}\label{eq_Ea_wersja_V}
	\E^a \left( X(\sigma_1) \in B^c(0,k), e^{-\int_0^{\sigma_1} V(X_s) \, ds} \right) \leq \E^a \left( e^{-\frac{1}{2C_*} \sigma_1 V(a)} \right) \leq \frac{C_{11}}{V(a)}.
	\end{equation}
	And because $V(a) \geq V(Ne_1)$
	\begin{equation}\label{eq_Ea_wersja_V(Ne_1)}
	\E^a \left( X(\sigma_1) \in B^c(0,k), e^{-\int_0^{\sigma_1} V(X_s) \, ds} \right) \leq \frac{C_{11}}{V(Ne_1)}.
	\end{equation}
	Moreover, if $a = y + uv_j(y) \notin B(0,N)$ for $y \in \overline{B(x,1)}$, $u \in \R$, $j \in \{1, \ldots, d\}$, then by the definition of $m(x,N)$ and the radial monotonicity of $V$ we have $V(a) \geq m(x,N)$. Consequently, we also have
	\begin{equation}\label{eq_Ea_wersja_m}
	\E^a \left( X(\sigma_1) \in B^c(0,k), e^{-\int_0^{\sigma_1} V(X_s) \, ds} \right) \leq \frac{C_{11}}{m(x,N)}.
	\end{equation}
	If $a=X(\sigma_1)$ is the point reached in the first step from $B(x,1)$, then $a=y+uv_j(y)$ for some $y\in\overline{B(x,1)}$, $u\in\R$ and $j\in\{1,\ldots,d\}$. In the case of a continuous exit, choose $y_n\in B(x,1)$ such that $y_n\to a$ and take $u=0$. Since $a\notin B(0,N)$, the continuity and radial monotonicity of $V$, together with the definition of $m(x,N)$, imply that $V(a)\geq m(x,N)$. Hence (\ref{eq_Ea_wersja_m}) also applies in this case.
	
The events $W$ consider the situation when the jump closest to zero is inside an ''annulus'' between balls of radii $k$ and $k+1$. To get an upper estimate, we may cover this set $B(0, k+1) \setminus B(0,k)$ by balls of radius $1$ and centers $x_i \in B(0, k+1) \setminus B(0,k)$, for $i \in \{1, \ldots, C_{12}k^{d-1}\}$. Since $|x_i| < k+1$ we have
	\begin{equation*}
	|x|-k+1 \leq |x-x_i| + |x_i| - k + 1 \leq |x-x_i| + 2 \leq 2(|x-x_i| + 1).
	\end{equation*}
	
	The proof is by induction on $l$. First assume $l=m \geq 2$. We have
	\begin{equation*}
		\begin{split}
		H_{m,k,m} (x) & \leq \sum_{i=1}^{C_{12}k^{d-1}} \E^x \left( S(x_i, m, t), e^{-\int_0^{\sigma_m} V(X_s)\, ds} \right) \\
		&\leq \sum_{i=1}^{C_{12}k^{d-1}} C_{10}(t) \left( \frac{2\overline{C}_{\nu} C_8(t)C_9}{V(Ne_1)} \right)^{l-2} \cdot \frac{1}{m(x,N)(|x-x_i|+1)^{1+\alpha} (V(x)+1)} \\
		&\leq C_{10}(t) \left( \frac{2\overline{C}_{\nu} C_8(t)C_9}{V(Ne_1)} \right)^{m-2} \cdot \frac{C_{13} k^{d-1}}{m(x,N)(|x|-|k|+1)^{1+\alpha} (V(x)+1)}
		\end{split}
	\end{equation*}
	from Lemma \ref{lem_woczek_do_a}, so the inequality in the statement of the Lemma holds.
	
	For $l=m=1$ we have, similarly as before,
	\begin{equation*}
	\begin{split}
	H_{1,k,1} (x)& \leq \sum_{i=1}^{C_{12}k^{d-1}}\E^x \left( S(x_i, 1, t), e^{-\int_0^{\sigma_1} V(X_s)\, ds} \right) \\
	&\leq \sum_{i=1}^{C_{12}k^{d-1}} \frac{C_6 (t)}{(|x-x_i|+1)^{1+\alpha} (V(x)+1)} \leq \frac{C_6 (t) C_{13} k^{d-1}}{(|x|-k+1)^{1+\alpha} (V(x)+1)},
	\end{split}
	\end{equation*}
	where the second inequality is as in Lemma \ref{lem_jeden_skok_do_a}.
	
	Now take $l=2$ and $m=1$. We get
	\begin{equation*}
	\begin{split}
	H_{1, k, 2} (x) &\leq \E^x \left( W(1,k,1,t), e^{-\int_0^{\sigma_1} V(X_s)\, ds} \E^{X(\sigma_1)} \left( X(\sigma_1) \in B^c(0,k), e^{-\int_0^{\sigma_1}V(X_s) \, ds} \right) \right) \\
	&\leq \frac{C_{11}}{m(x,N)} H_{1,k,1} (x) \leq \frac{C_{11}}{m(x,N)} \cdot \frac{C_6 (t) C_{13} k^{d-1}}{(|x|-k+1)^{1+\alpha} (V(x)+1)},
	\end{split}
	\end{equation*}
	where first we use the estimate from \eqref{eq_Ea_wersja_m} and then the result for $l=m=1$.
	
	For $l=1$ and $m=0$ this was already estimated in \eqref{eq_Ea_wersja_V}, we only add $(|x|-k+1)^{1+\alpha} \leq 2^{1+\alpha}$ and $V(x) +1 \leq 2V(x)$.
	
	The case $l=2$ and $m=0$ is very similar to what we have done before. We get
	\begin{equation*}
	\begin{split}
	H_{0,k,2} (x) &\leq \E^x \left( W(0,k,1,t), e^{-\int_0^{\sigma_1} V(X_s)\, ds} \E^{X(\sigma_1)} \left( X(\sigma_1) \in B^c(0,k), e^{-\int_0^{\sigma_1}V(X_s) \, ds} \right) \right) \\
	&\leq \frac{C_{11}}{m(x,N)} H_{0,k,1} (x) \leq \frac{C_{11}}{m(x,N)} \cdot \frac{2^{2+\alpha} C_{11}}{(|x|-k+1)^{1+\alpha} (V(x)+1)},
	\end{split}
	\end{equation*}
	
	Now assume the Lemma holds for some $l\geq \max\{2, m\}$. We get
	\begin{equation*}
		\begin{split}
			H_{m, k, l+1} (x) &\leq \E^x \left( W(m,k,l,t), e^{-\int_0^{\sigma_l} V(X_s) \, ds} \E^{X(\sigma_l)} \left( X(\sigma_1) \in B^c(0,k), e^{-\int_0^{\sigma_1} V(X_s) \, ds} \right) \right).
		\end{split}
	\end{equation*}
	Hence, from \eqref{eq_Ea_wersja_V(Ne_1)},
	\begin{equation*}
		H_{m, k, l+1} (x) \leq \frac{C_{11}}{V(Ne_1)} H_{m, k, l} (x)
	\end{equation*}
	so the Lemma is proved.
\end{proof}

\begin{lem}
\label{T_t_estimate}
	For every fixed $t>0$ there exists a sufficiently large $N=N(t)$ such that
	\begin{equation}
	\label{T_t_estimate_formula}
		T_t 1_{\R^d} (x) \leq \frac{c(t, N)}{m(x,N)(V(x)+1)(|x|+1)^{1+\alpha}}.
	\end{equation}
\end{lem}
\begin{proof} Fix $t>0$. Choose $N=N(t)\geq N_0$ sufficiently large so that
\begin{equation}
\label{condition1_on_N}
		V(Ne_1) \geq 4\max\{2\overline{C}_{\nu} C_8(t) C_9, C_{11}\}
	\end{equation}
and 	
\begin{equation}
\label{condition2_on_N}
		V(ke_1) \geq \frac{8C_*}{t} (d+\alpha) \log(k), \quad \text{for any $k \ge N$.}
	\end{equation}
Note that Assumption (V3) guarantees that there exists $N$ such that (\ref{condition2_on_N}) is satisfied.
	
	First assume $|x| \geq N$. Recall
	\begin{equation*}
		T_t 1_{\R^d} (x) \leq \begin{multlined}[t] \sum_{k=N}^{\infty} \sum_{l=1}^{\infty} \sum_{m=0}^l \E^x \left(W(m,k,l,t), \sigma_{l+1} \geq t, e^{-\int_0^t V(X_s) \, ds}\right) \\
			+\sum_{l=1}^{\infty} \E^x \left(\tilde{S}(N,l,t), e^{-\int_0^t V(X_s) \, ds} \right) 
			+ \E^x \left(\sigma_1 \geq t, e^{-\int_0^t V(X_s) \, ds} \right). \end{multlined}
	\end{equation*}
	For the first expression we have
	\begin{equation*}
		\begin{split}
		e^{-\int_0^t V(X_s) \, ds} &\leq e^{-\frac{1}{2}\int_0^t V(X_s) \, ds} e^{-\frac{1}{2}\int_0^{\sigma_l} V(X_s) \, ds} \leq e^{-\frac{t}{2} V((k-1)e_1)} e^{-\frac{1}{2}\int_0^{\sigma_l} V(X_s) \, ds} \\
		&\leq e^{-\frac{t}{4C_*} V(ke_1)} e^{-\frac{1}{2}\int_0^{\sigma_l} V(X_s) \, ds}.
		\end{split}
	\end{equation*}
	And now we use the previous lemmas. Note that $W(m, k, l, t)$ is empty for $k > |x|$. Consequently in all the following sums over $k$ we may restrict ourselves to $N \leq k \leq \lfloor |x| \rfloor$. We may apply Lemma \ref{lem_szacowanieW} for $\frac{1}{2} V$, which still satisfies all the conditions. In this case, we replace $m(x,N)$ with $\frac{1}{2} m(x,N)$. We get
	\begin{equation*}
		\begin{split}
		\sum_{k=N}^{\infty} &\sum_{l=2}^{\infty} \sum_{m=2}^l \E^x \left(W(m,k,l,t), \sigma_{l+1} \geq t, e^{-\int_0^t V(X_s) \, ds}\right) \\
		&\leq \begin{multlined}[t] \sum_{k=N}^{\lfloor |x| \rfloor} \sum_{l=2}^{\infty} \sum_{m=2}^l e^{-\frac{t}{4C_*} V(ke_1)} C_{10}(t) \left( \frac{4\overline{C}_{\nu} C_8(t)C_9}{V(Ne_1)} \right)^{m-2} \cdot \left( \frac{2C_{11}}{V(Ne_1)} \right)^{l-m} \\
			\cdot \frac{4C_{13} k^{d-1}}{m(x,N)(|x|-k+1)^{1+\alpha} (V(x)+1)} \end{multlined} \\
		&\leq \sum_{k=N}^{\lfloor |x| \rfloor} e^{-\frac{t}{4C_*} V(ke_1)} \frac{4C_{10}(t) C_{13} k^{d-1}}{m(x,N)(|x|-k+1)^{1+\alpha} (V(x)+1)} \sum_{l=2}^{\infty} l \cdot \left( \frac{2 \max\{2\overline{C}_{\nu} C_8(t) C_9, C_{11}\}}{V(Ne_1)} \right)^{l-2}.
		\end{split}
	\end{equation*}
	By (\ref{condition1_on_N}) we get
	\begin{equation*}
		\sum_{l=2}^{\infty} l \cdot \left( \frac{2\max\{2\overline{C}_{\nu} C_8(t) C_9, C_{11}\}}{V(Ne_1)} \right)^{l-2} \leq \sum_{l=2}^{\infty} \frac{l}{2^{l-2}} \leq c_1.
	\end{equation*}
	Therefore, the previous expression is bounded from above by
	\begin{equation*}
		c_1 \frac{4C_{10}(t) C_{13}}{m(x,N) (V(x)+1)} \sum_{k=N}^{\lfloor |x| \rfloor} e^{-\frac{t}{4C_*} V(ke_1)} \frac{k^{d-1}}{(|x|-k+1)^{1+\alpha}}.
	\end{equation*}
	By (\ref{condition2_on_N}) we get
	\begin{equation*}
		e^{-\frac{t}{4C_*} V(ke_1)} \leq e^{-\frac{t}{4C_*} \cdot \frac{4C_*}{t} (d+\alpha) \log(k)} = \frac{1}{k^{d+\alpha}}.
	\end{equation*}
	Using Lemma 2.5 from \cite{KS2025}, we get
	\begin{equation*}
		\sum_{k=N}^{\lfloor |x| \rfloor} e^{-\frac{t}{4C_*} V(ke_1)} \frac{k^{d-1}}{(|x|-k+1)^{1+\alpha}} \leq \sum_{k=N}^{\lfloor |x| \rfloor} \frac{1}{(|x|-k+1)^{1+\alpha}k^{1+\alpha}} \leq \frac{c_2}{(|x|+1)^{1+\alpha}},
	\end{equation*}
	so
	\begin{equation*}
		\sum_{k=N}^{\infty} \sum_{l=2}^{\infty} \sum_{m=2}^l \E^x \left(W(m,k,l,t), \sigma_{l+1} \geq t, e^{-\int_0^t V(X_s) \, ds}\right) \leq \frac{4c_3 C_{10}(t) C_{13}}{m(x,N) (V(x)+1)(|x|+1)^{1+\alpha}}.
	\end{equation*}
	
	Similarly, from Lemma \ref{lem_szacowanieW},
	\begin{equation*}
		\begin{split}
			\sum_{k=N}^{\infty} &\sum_{l=2}^{\infty} \E^x \left(W(1,k,l,t), \sigma_{l+1} \geq t, e^{-\int_0^t V(X_s) \, ds}\right) \\
			&\leq \sum_{k=N}^{\lfloor |x| \rfloor} \sum_{l=2}^{\infty} e^{-\frac{t}{4C_*}V(ke_1)} \cdot \frac{(2C_{11})^{l-1}}{V(Ne_1)^{l-2}} \cdot \frac{2C_6(t) C_{13} k^{d-1}}{m(x,N)(|x|-k+1)^{1+\alpha} (V(x)+1)} \\
			&\leq \frac{c_5C_6(t)C_{13}}{m(x,N) (V(x)+1)} \sum_{k=N}^{\lfloor |x| \rfloor} \frac{1}{(|x|-k+1)^{1+\alpha}k^{1+\alpha}} \leq \frac{c_6C_6(t)C_{13}}{m(x,N) (V(x)+1)(|x|+1)^{1+\alpha}}.
		\end{split}
	\end{equation*}
	Note that for $m=0$, $k\leq |x| < k+1$. From Lemma \ref{lem_szacowanieW}, we have
	\begin{equation*}
		\begin{split}
			\sum_{l=2}^{\infty} &\E^x \left(W(0,k,l,t), \sigma_{l+1} \geq t, e^{-\int_0^t V(X_s) \, ds}\right)
			\leq \sum_{l=2}^{\infty} e^{-\frac{t}{4C_*}V(ke_1)} \cdot \frac{( 2C_{11})^{l}}{V(Ne_1)^{l-2}} \cdot \frac{c_7}{m(x,N) (V(x)+1)} \\
			&\leq e^{-\frac{t}{4C_*}V(ke_1)} \frac{c_7}{m(x,N) (V(x)+1)} \cdot c_8 \leq \frac{c_9}{m(x,N) (V(x)+1)(|x|+1)^{1+\alpha}}.
		\end{split}
	\end{equation*}
	
	Now take $l=1$. By the definition of $m(x,N)$, on both events $W(0,k,1,t)$ and $W(1,k,1,t)$ we have $m(x,N) \leq V((k+1)e_1)$. Assumption (V1), continuity and the fact that $V(ke_1) \geq V(Ne_1) \geq 2$ give us $m(x,N) \leq V((k+1)e_1) \leq \frac{3C_*}{2} V(ke_1)$. By (\ref{condition2_on_N}) we have
	\begin{equation*}
		e^{-\frac{t}{4C_*}V(ke_1)} = e^{-\frac{t}{8C_*}V(ke_1)} \cdot e^{-\frac{t}{8C_*}V(ke_1)} \leq e^{-\frac{t}{8C_*}\cdot \frac{8C_*}{t} (d+\alpha)\log(k)} \cdot \frac{8C_*}{tV(ke_1)} \leq \frac{c_{10}(t)}{k^{d+\alpha}m(x,N)}.
	\end{equation*}
	Hence from Lemma \ref{lem_szacowanieW}
	\begin{equation*}
		\begin{split}
		\sum_{k=N}^{\infty} &\left(\E^x \left(W(0,k,1,t), \sigma_2\geq t, e^{-\int_0^t V(X_s) \, ds}\right) + \E^x \left(W(1,k,1,t), \sigma_2\geq t, e^{-\int_0^t V(X_s) \, ds}\right)\right) \\
		&\leq \sum_{k=N}^{\lfloor |x| \rfloor} e^{-\frac{t}{4C_*}V(ke_1)} \cdot \frac{c_{11}(t)k^{d-1}}{(|x|-k+1)^{1+\alpha} (V(x)+1)} \leq \sum_{k=N}^{\lfloor |x| \rfloor} \frac{c_{12}(t)}{(|x|-k+1)^{1+\alpha} k^{1+\alpha} m(x,N) (V(x)+1)} \\
		&\leq \frac{c_{13}(t)}{m(x,N)(V(x)+1)(|x|+1)^{1+\alpha}}.
		\end{split}
	\end{equation*}
	Combining this with the previous results, we get
	\begin{equation*}
		\sum_{k=N}^{\infty} \sum_{l=1}^{\infty} \sum_{m=0}^l \E^x \left(W(m,k,l,t), \sigma_{l+1} \geq t, e^{-\int_0^t V(X_s) \, ds}\right) \leq \frac{c_{14}(t)}{m(x,N)(V(x)+1)(|x|+1)^{1+\alpha}}.
	\end{equation*}
	
	Now we consider the case when the last step is near zero. From Lemma \ref{lem_woczek_do_zera} and \ref{lem_jeden_skok} we have
	\begin{equation*}
		\begin{split}
		&\sum_{l=1}^{\infty} \E^x \left(\tilde{S}(N,l,t), e^{-\int_0^t V(X_s) \, ds} \right) \leq \begin{multlined}[t] \sum_{l=2}^{\infty} C_7(t,N) \left( \frac{2\overline{C}_{\nu} C_8(t) C_9}{V(Ne_1)} \right)^{l-2} \\
			\cdot \frac{1}{m(x,N)|x|^{1+\alpha} (V(x)+1)} + \frac{C_5(t, N)}{|x|^{1+\alpha} (V(x)+1)} \end{multlined} \\
		&\leq \frac{c_{15}(t,N)}{m(x,N)(|x|+1)^{1+\alpha} (V(x)+1)} + \frac{C_5(t, N)V(Ne_1)}{|x|^{1+\alpha} (V(x)+1) m(x,N)} \leq \frac{c_{16}(t,N)}{m(x,N)(|x|+1)^{1+\alpha} (V(x)+1)},
		\end{split}
	\end{equation*}
	because, for the term correspondent to $l=1$ we may assume $\P^x(\tilde{S}(N,1,t)) >0$. On the event $\tilde{S}(N,1,t)$ we have $X(\sigma_1) \in B(0,N)$. Moreover, there exists $y \in \overline{B(x,1)}$, $u \in \R$ and $j \in \{1, \ldots, d\}$ such that $X(\sigma_1) = y+uv_j(y)$, so
	\begin{equation*}
		\inf_{y \in \overline{B(x,1)}, u\in \R, j \in \{1, \ldots, d\} } V(|y+uv_j(y)|e_1) \leq V(X(\sigma_1)) \leq V(Ne_1).
	\end{equation*}
	Hence by the definition of $m(x,N)$ we get $m(x,N) = V(Ne_1)$.
	
	Now we estimate the last part, $\E^x \left(\sigma_1 \geq t, e^{-\int_0^t V(X_s) \, ds} \right)$. By similar arguments as before, in this case we get
	\begin{equation*}
		\begin{split}
		e^{-\int_0^t V(X_s) \, ds} &\leq e^{-c_{17}tV(x)} \leq e^{-\frac{t}{2} c_{17} V(x)} \cdot \left(\frac{c_{18}(t)}{V(x)}\right)^2 \leq e^{-\frac{t}{2} c_{17} V(x)} \cdot \frac{c_{18}(t)}{V(x)} \cdot \frac{c_{18}(t)}{m(x,N)} \\
		&\leq \frac{c_{19}(t)}{(|x|+1)^{1+\alpha} (V(x)+1) m(x,N)}.
		\end{split}
	\end{equation*}
	
	Therefore
	\begin{equation*}
		T_t 1_{\R^d} (x) \leq \frac{c_{20}(t)}{m(x,N)(V(x)+1)(|x|+1)^{1+\alpha}}.
	\end{equation*}
	
	Now assume $|x|<N$. Since in the definition of $m(x,N)$ we may take $y=x$ and $u=0$, radial monotonicity gives us $m(x,N) = V(Ne_1)$. Moreover, $V(x)+1 \leq V(Ne_1)+1$. Then
	\begin{equation*}
		T_t 1_{\R^d} (x) \leq 1 \leq \frac{V(Ne_1)(V(Ne_1)+1)(N+1)^{1+\alpha}}{m(x,N)(V(x)+1)(|x|+1)^{1+\alpha}}.
	\end{equation*}
This gives (\ref{T_t_estimate_formula}).
\end{proof}

\begin{proof}[Proof of Theorem \ref{ground_estimates_log}]
Take $t=1$, and let $N=N(1)$ be chosen as in Lemma \ref{T_t_estimate}. By this lemma for any $x \in \R^d$ we obtain
\begin{align*}
\frac{\varphi(x)}{\|\varphi\|_{\infty}}
=e^{\lambda}\frac{T_1\varphi(x)}{\|\varphi\|_{\infty}}
\leq e^{\lambda}T_1 1_{\R^d}(x) \leq \frac{c}{m(x,N)(V(x)+1)(|x|+1)^{1+\alpha}}
\leq \frac{c}{(V(x)+1)(|x|+1)^{1+\alpha}},
\end{align*}
where in the last inequality we used $m(x,N)\geq V(Ne_1)>0$ and absorbed the fixed factor $1/V(Ne_1)$ into the constant.
\end{proof}

\section{Lower bound estimates of the ground state}

In the following part, we obtain the lower bound. In the whole section, we assume (A0) and (Z0).

In the beginning of this section we use similar concepts as in \cite{KR2020} and \cite{KRS2021}. Thus the following definitions follow \cite{KR2020} and \cite{KRS2021}.

We truncate the density $\nu$  and  the truncated density will be denoted by $\mu^{(\delta)}$. One may easily prove that there exists $\delta_{0} \in (0,1/24]$ such that for any $\delta \in (0,\delta_{0}]$ the following construction of $\mu^{(\delta)}: \R \setminus \{0\} \to [0,\infty)$ is possible. For $x \in (0,\delta]$ we put $\mu^{(\delta)}(x) = \nu(x)$, for $x \in (\delta, 2 \delta)$ we put $\mu^{(\delta)}(x) \in [0,\nu(x)]$ and for $x \ge 2 \delta$ we put $\mu^{(\delta)}(x) = 0$. Moreover, $\mu^{(\delta)}$ is constructed so that $\mu^{(\delta)} \in C^1(0,\infty)$, $(\mu^{(\delta)})'(x) \le 0$ for $x \in (0,\infty)$, $-(\mu^{(\delta)})'(x)/x$ is nonincreasing on $(0,\infty)$ and satisfies $\mu^{(\delta)}(-x) =\mu^{(\delta)}(x)$ for $x \in (0,\infty)$.

Let us choose $\delta \in (0,\delta_{0}]$. We define
$$
\mathcal{G}^{(\delta)} f(x) = \frac{1}{2} \int_{\R} (f(x+w) + f(x-w) - 2 f(x)) \mu^{(\delta)}(w) \, dw.
$$
By $g_{t}^{(\delta)}$ we denote the heat kernel corresponding to $\mathcal{G}^{(\delta)}$ that is 
$$
\frac{\partial}{\partial t} g_{t}^{(\delta)}(x) = \mathcal{G}^{(\delta)} g_{t}^{(\delta)}(x), \quad t > 0, \, x \in \R,
$$
$$
\int_{\R} g_{t}^{(\delta)}(x) \, dx = 1, \quad t > 0.
$$
It is well known that $g_{t}^{(\delta)}(x)$ belongs to $C^1((0,\infty))$ as a function of $t$ and  belongs to $C^2(\R)$ as a function of $x$.

Let $B(x) = (b_{ij} (x)) = A^{-1} (x)$. The coordinates of $B(x)$ satisfy conditions \eqref{bounded} and \eqref{Lipschitz}, possibly with different constants. By increasing $\eta_1$ and $\eta_3$, if necessary, we assume that the same constants $\eta_1$ and $\eta_3$ may be used for both $A(\cdot)$ and $B(\cdot)$.

Let $\varepsilon_0$ be the constant from \cite[Remark 4.6]{KR2020} corresponding to the matrix $B = A^{-1}$ and put $\kappa_A = \sup_{v \in \R^d, 1 \leq i \leq d} |a_i (v)|$. Choose $\varepsilon \in (0, 1]$ sufficiently small so that all the restrictions on $\varepsilon$ imposed in Section 4 of \cite{KR2020} are satisfied and $\varepsilon \leq \frac{d \eta_1^2 \varepsilon_0}{\frac{3}{2} + 2\kappa_A}$. Finally, put $\delta = \min \{ \delta_0, \varepsilon \alpha/(8d+8\beta + 16), \varepsilon/(d\eta_1^2)\}$. Then in particular $\left( \frac{3}{2} + 2\kappa_A \right) \delta \leq \varepsilon_0$. From now on, for the fixed value of $\delta$ we write $\mu = \mu^{(\delta)}$, $g_{t} = g_{t}^{(\delta)}$. In all applications of the estimates from \cite{KR2020} below, we fix the time horizon $\tau = 1$.

We divide $\mathcal{L}$, where $\mathcal{L}$ is the generator of the process $X$ and was defined in the introduction, into two parts $\mathcal{L} f(x) = \tilde{\mathcal{L}} f(x) + \mathcal{R} f(x)$, where
\begin{equation*}
	\tilde{\mathcal{L}} f(x) =  \frac{1}{2} \sum_{i = 1}^d   \int_{\R} \left[f(x + a_i(x) w) + f(x - a_i(x) w) - 2 f(x)\right] \mu(w) \, dw.
\end{equation*}
We construct the heat kernel $u(t,x,y)$ corresponding to the operator $\tilde{\mathcal{L}}$. This will be done by using Levi's method. 

For each $z \in \R^d$ we define
\begin{equation*}
	\mathcal{L}^z f(x) =  \frac{1}{2} \sum_{i = 1}^d   \int_{\R} \left[f(x + a_i(z) w) + f(x - a_i(z) w) - 2 f(x)\right] \mu(w) \, dw.
\end{equation*}

Let $G_t(x) = g_{t}(x_1) \ldots g_{t}(x_d)$ for $t > 0$ and $x = (x_1,\ldots,x_d) \in \R^d$. For any $y \in \R^d$, $i = 1, \ldots, d$ we put $b_i(y) = (b_{i1}(y),\ldots, b_{id}(y)).$ For any $t > 0$, $x, y \in \R^d$ we define
\begin{equation*}
	p_y(t,x) = \det(B(y)) G_t(x(B(y))^T) = \det(B(y)) g_{t}(b_1(y) x) \ldots g_{t}(b_d(y) x).
\end{equation*}
It may be easily checked that for each fixed $y \in \R^d$ the function $p_y(t,x)$ is the heat kernel of $\mathcal{L}^y$ that is
\begin{equation*}
	\frac{\partial}{\partial t} p_y(t,x) = \mathcal{L}^y p_y(t,\cdot)(x), \quad t > 0, \, x \in \R^d,
\end{equation*}
\begin{equation*}
	\int_{\R^d} p_y(t,x) \, dx = 1, \quad t > 0.
\end{equation*}
For $x, y \in \R^d$, $t > 0$, let
\begin{equation*}
	q_0(t,x,y) = \mathcal{L}^{x}p_y(t,\cdot)(x-y) - \mathcal{L}^{y} p_y(t,\cdot)(x-y),
\end{equation*}
and for $n \in \N$ let
\begin{equation*}
	q_n(t,x,y) = \int_0^t \int_{\R^d} q_0(t-s,x,z)q_{n-1}(s,z,y) \, dz \, ds.
\end{equation*}
For $x, y \in \R^d$, $t > 0$ we define
\begin{equation*}
	q(t,x,y) = \sum_{n = 0}^{\infty} q_n(t,x,y)
\end{equation*}
and 
\begin{equation}
	\label{defu}
	u(t,x,y) = p_y(t,x-y) + \int_0^t \int_{\R^d} p_z(t-s,x-z)q(s,z,y) \, dz \, ds.
\end{equation}

Let us introduce the following notation
\begin{equation*}
	\nu_0 (x) = \nu(x) - \mu(x).
\end{equation*}

We will also use the process corresponding to the truncated L{\'e}vy density $\mu$. Let $\tilde{Z}^{(1)}, \ldots, \tilde{Z}^{(d)}$ be independent one-dimensional L{\'e}vy processes with L{\'e}vy density $\mu$ and let $J^{(1)}, \ldots, J^{(d)}$ be independent compound Poisson processes with L{\'e}vy density $\nu_0$ independent of $\tilde{Z} = (\tilde{Z}^{(1)}, \ldots, \tilde{Z}^{(d)})^T$. Since $\nu = \mu + \nu_0$ the driving process $Z$ may be realized on the same probability space in the form $Z = \tilde{Z} + J$, where $J = (J^{(1)}, \ldots, J^{(d)})^T$. The total density of $J$ is
\begin{equation*}
	\hat{\lambda} := d \int_{\R} \nu_0 (w) \, dw < \infty.
\end{equation*}
Let $\tilde{X}$ be the unique strong solution of
\begin{equation*}
	d\tilde{X}_t = A(\tilde{X}_{t^-}) d\tilde{Z}_t, \quad \tilde{X}_0 = x.
\end{equation*}
We denote its probability law and expectation by $\tilde{\P}^x$ and $\tilde{\E}^x$, respectively, and for an open set $D \subset \R^d$ we put
\begin{equation*}
	\tilde{\tau}_D = \inf \{ t> 0: \tilde{X}_t \notin D\}.
\end{equation*}
The generator of $\tilde{X}$ is $\tilde{\mathcal{L}}$ and, by
\cite[Theorem 5.6 and the proof of Theorem 1.1]{KR2020},
applied to the L{\'e}vy density $\mu$, the function $u(t,x,y)$
defined in \eqref{defu} is its transition density; in particular
\begin{equation*}
	\tilde{\P}^x (\tilde{X}_t \in D) = \int_D u(t,x,y) \, dy, \quad t>0.
\end{equation*}

Let $N_t$ denote the total number of jumps of the processes $J^{(1)}, \ldots, J^{(d)}$ in the time interval $(0, t]$. Then $N = (N_t)_{t \geq 0}$ is the Poisson process with intensity $\hat{\lambda}$, in particular
\begin{equation*}
	\P (N_t = 0) = e^{-\hat{\lambda}t}.
\end{equation*}
By pathwise uniqueness, we have $X_s = \tilde{X}_s$ for every $s \in [0,t]$ on the event $\{N_t = 0\}$.

\begin{lem}\label{lem_szacowanie_p}
	Let $0 < r < \delta$. There exist constants $C_{14}, C_{15}$, such that for $0 < s\leq \min\{C_{14}, 1/h(\frac{r}{2C_{15}}), r^6\}$ we have
	\begin{equation*}
		\tilde{\P}^x \left( \tilde{\tau}_{B(x, r)} > s, \tilde{X}_s \in B\left(x, \frac{r}{2}\right) \right) \geq c.
	\end{equation*}
\end{lem}

\begin{proof}
	We have from the strong Markov property
	\begin{equation*}
		\begin{split}
			\tilde{\P}^x &\left( \tilde{\tau}_{B(x, r)} > s, \tilde{X}_s \in B\left(x, \frac{r}{2}\right) \right) = \tilde{\P}^x \left( \tilde{X}_s \in B\left(x, \frac{r}{2}\right) \right) - \tilde{\P}^x \left( \tilde{\tau}_{B(x, r)} < s, \tilde{X}_s \in B\left(x, \frac{r}{2}\right) \right)\\
			&= \tilde{\P}^x \left( \tilde{X}_s \in B\left(x, \frac{r}{2}\right) \right) - \tilde{\E}^x \left( \tilde{\tau}_{B(x,r)} <s, \tilde{\P}^{\tilde{X}(\tilde{\tau}_{B(x,r)})} \left( \tilde{X}_{s-s_1} \in B\left(x, \frac{r}{2}\right) \Big\rvert_{s_1=\tilde{\tau}_{B(x,r)}} \right) \right).
		\end{split}
	\end{equation*}
	
	First, we find a lower bound for $\tilde{\P}^x \left( \tilde{X}_s \in B\left(x, \frac{r}{2}\right) \right)$. Let $g_s^{\nu}$ denote the transition density of the one-dimensional Lévy process with Lévy density $\nu$, and let $\pi_s$ denote the distribution at time $s$ of the compound Poisson process with Lévy density $\nu_0 = \nu - \mu$. Since $\nu = \mu + \nu_0$, we have $g_s^{\nu} = g_s * \pi_s$. Since $g_s$ is symmetric and unimodal $g_s^{\nu} (0) = \int_{\R} g_s (-z) \pi_s (dz) \leq g_s (0)$. On the other hand, \cite{BGR2014} gives $g_s^{\nu} (0) \geq c_1 \psi^{-} (\frac{1}{s})$. Consequently, $g_s (0) \geq c_1 \psi^{-} (\frac{1}{s})$ and hence by \eqref{eqiv} $g_s (0) \geq \frac{c_1}{h^{-1}(\frac{1}{2s})}$. Since $h^{-1} (\frac{\lambda^{\alpha}\theta}{C_1}) \leq \frac{1}{\lambda}h^{-1}(\theta)$ from \eqref{h-scaling_l} and we may take $C_1$ and $\lambda$ such that $\frac{\lambda^{\alpha}}{C_1} = \frac{1}{2}$, so we get $h^{-1}(\frac{1}{2s}) \leq c_2 h^{-1}(\frac{1}{s})$. From Lemma 2.8 \cite{KR2020}, we obtain
	\begin{equation*}
		g_s(0) - g_s(y) \leq \frac{c_3|y|}{h^{-1}(\frac{1}{s})} (\tilde{g}_s^{(\varepsilon)}(y) + \tilde{g}_s^{(\varepsilon)}(0)) \leq \frac{c_4|y|}{(h^{-1}(\frac{1}{s}))^2},
	\end{equation*}
	where
	\begin{equation*}
		\tilde{g}_{t}^{(\eps)}(x) = \left\{              
		\begin{array}{lll}                   
			\frac{1}{h^{-1}\left(\frac{1}{t}\right)} \wedge \frac{t h(|x|)}{|x|}&\text{for}& |x| < \eps, \\  
			c_{\eps} t^{(d + \beta -1)/\alpha} e^{-|x|} &\text{for}& |x| \ge \eps.
		\end{array}
		\right.
	\end{equation*}
	Choose $c_{*} > 0$ sufficiently small, so that $c_5 - c_4 c_{*} > 0$. Thus
	\begin{equation*}
		g_s(y) \geq g_s(0) - \frac{c_4|y|}{(h^{-1}(\frac{1}{s}))^2} \geq \frac{c_5}{h^{-1}(\frac{1}{s})} - \frac{c_4|y|}{(h^{-1}(\frac{1}{s}))^2} \geq \frac{c_6}{h^{-1}(\frac{1}{s})}
	\end{equation*}
	whenever $|y| \leq c_{*} h^{-1}(\frac{1}{s})$. Choose $C_{15}$ sufficiently small, so that $\sqrt{d}\eta_1 C_{15} \leq c_{*}$. Since $|b_i (y) (x-y)| \leq \sqrt{d} \eta_1 |x-y|$, $i = 1, \ldots d$ and $\inf_{y \in \R^d} \det B(y) > 0$ we obtain
	\begin{equation*}
		p_y(s, x-y) = \det B(y) \prod_{i=1}^{d} g_s (b_i (y) (x-y)) \geq \frac{c_7}{(h^{-1}(\frac{1}{s}))^d}
	\end{equation*}
	for $x, y \in \Rd$ such that $|x-y| \leq C_{15} h^{-1}(\frac{1}{s})$. If $s\leq 1/h(\frac{r}{2C_{15}})$, then $r\geq 2C_{15}h^{-1}(\frac{1}{s})$, so
	\begin{equation*}
		\int_{B(x, \frac{r}{2})} p_y(s, x-y) \, dy \geq  \int_{B(x, C_{15}h^{-1}(\frac{1}{s}))} p_y(s, x-y) \, dy \geq \int_{B(x, C_{15}h^{-1}(\frac{1}{s}))} \frac{c_7}{(h^{-1}(\frac{1}{s}))^d} \, dy = c_8.
	\end{equation*}
	From Proposition 4.12 (93) and then Proposition 4.10 (79) \cite{KR2020}, we have
	\begin{equation*}
		\begin{multlined}[t]
			\left| \int_{B(x, \frac{r}{2})} \int_0^s \int_{\Rd} p_z(s-t, x-z) q(t, z, y) \, dzdtdy \right| \leq \int_0^s \int_{\Rd} p_z(s-t, x-z) \int_{\Rd} |q(t, z, y)| \, dydzdt \\
			\leq c_9 \int_0^s t^{\frac{\alpha}{3\beta}-1} \int_{\Rd} p_z(s-t, x-z) \, dz dt \leq c_{10} \int_0^s t^{\frac{\alpha}{3\beta}-1} \, dt = c_{11} s^{\frac{\alpha}{3\beta}}.
		\end{multlined}
	\end{equation*}
	Consequently,
	\begin{equation*}
		\begin{split}
			\tilde{\P}^x \left( \tilde{X}_s \in B\left(x, \frac{r}{2}\right) \right) &= \int_{B(x, \frac{r}{2})} u (s, x, y) dy \geq c_{12} - c_{13}s^{\frac{\alpha}{3\beta}}.
		\end{split}
	\end{equation*}
	
	Fix $\omega$, let $\tilde{\tau}_{B(x,r)} (\omega) = s_1$, $t = s - s_1$ and $\tilde{X}_{\tilde{\tau}_{B(x, r)}(\omega)}(\omega) = z$. Now we want to find an upper bound for
	\begin{equation}\label{rownosc_pomocnicza_i+ii}
		\int_{B(x, \frac{r}{2})} u(t, z, y) dy =  \int_{B(x, \frac{r}{2})} p_y(t, z-y) dy + \int_0^t \int_{\Rd} p_w (t-u, z-w) \int_{B(x, \frac{r}{2})} q(u, w, y) dy dw du.
	\end{equation}
	Again using the results from Proposition 4.12 and then Proposition 4.10 \cite{KR2020}, we estimate the second term in \eqref{rownosc_pomocnicza_i+ii} from above by
	\begin{equation*}
		\int_0^t \int_{\Rd} p_w (t-u, z-w) dw c_{14} u^{\frac{\alpha}{3\beta}-1} du \leq c_{15} \int_0^t u^{\frac{\alpha}{3\beta}-1} du \leq c_{16} t^{\frac{\alpha}{3\beta}} \leq c_{16}s^{\frac{\alpha}{3\beta}}.
	\end{equation*}
	
	We have
	\begin{equation*}
		\begin{split}
			\int_{B(x, \frac{r}{2})} p_y(t, z-y) dy &\leq c_{17}\int_{B(x, \frac{r}{2})} G_t((z-y)(B(y))^T) dy \leq c_{18} \int_{B(x, \frac{r}{2})} G_t((z-y)(B(y))^T) |J_{\tilde{\Psi}(y)}| dy \\
			& = c_{18} \int_{\tilde{\Psi} (B(x, \frac{r}{2}))} G_t(w) dw,
		\end{split}
	\end{equation*}
	where $\tilde{\Psi} (y) = (z-y)(B(y))^T$ and $J_{\tilde{\Psi}(y)}$ is its Jacobian determinant, because we get $2 |\det B(y)| \geq |J_{\tilde{\Psi} (y)}| \geq \frac{1}{2} |\det B(y)|$ from \cite{KR2020} Remark 4.6.
	
	Put $y \in B(x, \frac{r}{2})$. Note that from the proof of Lemma 3.2  \cite{KRS2021} $|(z-y)(B(y))^T| \geq c_{19} |z-y| \geq c_{19} \cdot \frac{r}{2}$. We also get $|z-x| \leq r + 2\kappa_A \delta$ and
	\begin{equation*}
		|z-y| \leq \frac{3r}{2} + 2\kappa_A \delta \leq \left( \frac{3}{2} + 2\kappa_A \right) \delta \leq \varepsilon_0.
	\end{equation*}
	Therefore, we may apply Remark 4.6 from \cite{KR2020} to the map $\tilde{\Psi} (y) = (z-y) (B(y))^T$. We get $|(z-y)(B(y))^T| \leq c_{20} |z-y| \leq c_{21}$. So $\tilde{\Psi} (B(x, \frac{r}{2})) \subseteq \{w \in \Rd: c_{19} \cdot \frac{r}{2} \leq |w| \leq c_{21}\} \subseteq \bigcup_{i=1}^d \{w = (w_1, \dots, w_d) \in \Rd: c_{22}r \leq |w_i| \leq c_{21}\}$ for some $c_{22}$. By increasing $c_{21}$ and decreasing $c_{22}$, if necessary, we may assume that $c_{21} \geq \varepsilon$ and $0 < c_{22} \leq 1$. Since $r < \delta \leq \frac{\varepsilon}{d \eta_1^2} \leq \varepsilon$, we consequently have $c_{22} r < \varepsilon \leq c_{21}$. Therefore
	\begin{equation*}
		\begin{split}
			\int_{\tilde{\Psi} (B(x, \frac{r}{2}))} G_t(w) dw &\leq 2d \int_{c_{22}r}^{c_{21}} g_t (w_i) \, dw_i \leq c_{23} \int_{c_{22}r}^{c_{21}} \tilde{g}_t^{(\varepsilon)} (w_i) \, dw_i \\
			&\leq c_{23} \left( \int_{c_{22}r}^{\varepsilon} \frac{th(w_i)}{w_i} \, dw_i + \int_{\varepsilon}^{c_{21}} c_{24} t^{\frac{d+\beta-1}{\alpha}} e^{-w_i} \, dw_i \right) \\
			&\leq c_{23} \left( \varepsilon \cdot \frac{th(c_{22}r)}{c_{22}r} + c_{25} t^{\frac{d+\beta-1}{\alpha}} \right) \leq c_{26} t^{\frac{1}{2}} + c_{25} t^{\frac{d+\beta-1}{\alpha}},
		\end{split}
	\end{equation*}
	where the first inequality follows from Lemma 2.8 \cite{KR2020} (34) and the last one from Lemma 2.3 \cite{KR2020}, because if $h(c_{22}r) \leq r^{-2} h(c_{22})$, then, for $t \leq r^6$,
	\begin{equation*}
		\frac{th(c_{22}r)}{c_{22}r} \leq c_{26} tr^{-3} \leq c_{26} t^{\frac{1}{2}}.
	\end{equation*}
	
	Hence we may estimate \eqref{rownosc_pomocnicza_i+ii} from above by $c_{16}s^{\frac{\alpha}{3\beta}} + c_{26} s^{\frac{1}{2}} + c_{25} s^{\frac{d+\beta-1}{\alpha}}$. It follows that
	\begin{equation*}
		\tilde{\P}^x \left( \tilde{\tau}_{B(x, r)} > s, \tilde{X}_s \in B\left(x, \frac{r}{2}\right) \right) > c_{12} - (c_{13} + c_{16}) s^{\frac{\alpha}{3\beta}} - c_{26} s^{\frac{1}{2}} - c_{25} s^{\frac{d+ \beta -1}{\alpha}}.
	\end{equation*}
	Choose $C_{14} \in (0, 1]$ sufficiently small so that
	\begin{equation*}
		(c_{13} + c_{16}) C_{14}^{\frac{\alpha}{3\beta}} + c_{26} C_{14}^{\frac{1}{2}} + c_{25} C_{14}^{\frac{d+ \beta -1}{\alpha}} \leq \frac{c_{12}}{2}.
	\end{equation*}
	Thus, for $0 < s \leq \min\{C_{14}, 1/h(\frac{r}{2C_{15}}), r^6\}$ we have
	\begin{equation*}
		\tilde{\P}^x \left( \tilde{\tau}_{B(x, r)} > s, \tilde{X}_s \in B\left(x, \frac{r}{2}\right) \right) \geq \frac{c_{12}}{2}.
	\end{equation*}
\end{proof}

\begin{lem}\label{lem_wersja_dla_przekroju}
	Let $0 < r < \delta$ and denote by $\check{B} (x, r)$ a Borel subset of $B(x, \frac{r}{2})$, such that for any $r' \in (0, \frac{r}{2}]$ we have $m(\check{B} (x, r) \cap B(x,r')) \geq C_{16} r'^d >0$, where $m$ is the Lebesgue measure and $C_{16}$ some fixed constant. Then there exists $C_{17}$, such that for $0 < s\leq \min\{C_{17}, 1/h(\frac{r}{2C_{15}}), r^6\}$ we have
	\begin{equation*}
		\tilde{\P}^x \left( \tilde{\tau}_{B(x, r)} > s, \tilde{X}_s \in \check{B} \left(x,r \right) \right) \geq c.
	\end{equation*}
\end{lem}

\begin{proof}
	We have
	\begin{equation*}
		\begin{split}
			\int_{\check{B}\left(x, r\right)} p_y(s, x-y) \, dy &\geq \int_{\check{B}\left(x, r\right) \cap B\left(x, C_{15}h^{-1} \left(\frac{1}{s}\right) \right)} p_y(s, x-y) \, dy \geq \int_{\check{B}\left(x, r\right) \cap B\left(x, C_{15}h^{-1} \left(\frac{1}{s}\right) \right)} \frac{c_1}{(h^{-1}\left(\frac{1}{s}\right))^d} \, dy \\
			&\geq \frac{c_1}{\left(h^{-1}\left(\frac{1}{s}\right)\right)^d} C_{16} \left(C_{15}h^{-1} \left(\frac{1}{s}\right)\right)^d = c_3.
		\end{split}
	\end{equation*}
	Moreover
	\begin{equation*}
		\begin{multlined}[t]
			\tilde{\E}^x \left( \tilde{\tau}_{B(x,r)} <s, \left( \tilde{\P}^{\tilde{X}(\tilde{\tau}_{B(x,r)})} \left( \tilde{X}_{s-s_1} \in \check{B}\left(x, r\right) \right)_{s_1=\tilde{\tau}_{B(x,r)}} \right) \right) \\
			\leq \tilde{\E}^x \left( \tilde{\tau}_{B(x,r)} <s, \tilde{\P}^{\tilde{X}(\tilde{\tau}_{B(x,r)})} \left( \tilde{X}_{s-s_1} \in B\left(x, \frac{r}{2}\right) \Big\rvert_{s_1=\tilde{\tau}_{B(x,r)}} \right) \right),
		\end{multlined}
	\end{equation*}
	so the remaining proof is the same as the proof of \ref{lem_szacowanie_p}.
\end{proof}

\begin{lem}\label{lem_czas_wyjscia}
	There exists $C_{18} > 0$ such that for all $x\in \Rd$ and $R>0$, if $r \in \left(0, \min \left(\delta, \frac{R}{2} \right) \right)$ and $0 < s \leq \min\{C_{17}, 1/h(\frac{r}{2C_{15}}), r^6\}$, we have
	\begin{equation*}
		\P^y (\tau_{B(x,R)} > s, X_s \in B(x, r)) \geq C_{18}
	\end{equation*}
	for all $y \in B(x,r)$.
\end{lem}

\begin{proof}
	Let us choose $\check{B} \left( y, r \right) = B \left( y, \frac{r}{2} \right) \cap B(x, r)$. 
	
	Note that for $y\in B(x,r)$ and $0<r'\le r/2$, the intersection $B(x,r)\cap B(y,r')$ contains a ball of radius $r'/2$. Hence its Lebesgue measure is bounded from below by $c r'^d$. Consequently, $\check{B}(y,r)$ satisfies the measure condition in Lemma \ref{lem_wersja_dla_przekroju}. Thus we get
	\begin{equation*}
		\begin{split}
			\P^y (\tau_{B(x,R)} >s, X_s \in B(x, r)) &\geq \P^y (N_s = 0, \tilde{\tau}_{B(x,R)} >s, \tilde{X}_s \in B(x, r)) \\
			&\geq \P^y \left(N_s=0, \tilde{\tau}_{B(y,r)} >s, \tilde{X}_s \in B \left( y, \frac{r}{2} \right) \cap B(x, r)\right) \\
			&= e^{-\hat{\lambda}s} \tilde{\P}^y \left( \tilde{\tau}_{B(y,r)} >s, \tilde{X}_s \in B \left( y, \frac{r}{2} \right) \cap B(x, r)\right) \\
			&\geq e^{-\hat{\lambda}s} c \geq e^{-\hat{\lambda}C_{17}} c,
		\end{split}
	\end{equation*}
	because $B(y,r) \subset B(x, R)$.
\end{proof}

\begin{lem}\label{lem_geometric_large_scale}
There exist constants
$C_{19},C_{20}\in(0,1)$ and $C_{21}>0$ such that for every
$x\in\R^d\setminus\{0\}$ there exist $j\in\{1,\ldots,d\}$ and an
interval $I_x\subset\R$ satisfying $|I_x|\geq C_{19}|x|,$ and such that, for every $u\in I_x$,
$$
x+u a_j(x)\in B(0,C_{20}|x|)
\qquad\text{and}\qquad
|u|\leq C_{21}|x|.
$$
\end{lem}

\begin{proof}
Recall that $B(x)=A(x)^{-1}$. By (A0), the matrices $B(x)$ are
uniformly bounded. Consequently, there exists $\gamma>0$ such that
for every unit vector $e\in\R^d$ and every $x\in\R^d$,
$$
\max_{1\leq j\leq d}
\left|\langle e,a_j(x)\rangle\right|\geq\gamma.
$$
Indeed, this follows from
$$
e=B(x)^T A(x)^T e
$$
and from the fact that the coordinates of $A(x)^T e$ are
$\langle e,a_j(x)\rangle$, $j=1,\ldots,d$.

Choose $\theta\in(0,1)$ sufficiently small so that
$$
2\kappa_A^2\theta\leq\frac{\gamma}{2}
\qquad\text{and}\qquad
\gamma\theta<1.
$$
Fix $x\neq0$, put $e=x/|x|$, and choose $j$ and
$\sigma\in\{-1,1\}$ such that $\langle e,\sigma a_j(x)\rangle\leq-\gamma.$ Define
$$
I_x=\{\sigma q|x|:q\in[\theta,2\theta]\}.
$$
Then $|I_x|=\theta|x|$. Moreover, if
$u=\sigma q|x|\in I_x$, then
$|x+u a_j(x)|^2 = |x|^2\left|e+q\sigma a_j(x)\right|^2
\le |x|^2 \left(1-2\gamma q+\kappa_A^2q^2\right)
\leq |x|^2(1-\gamma\theta)$. The assertion follows by taking $C_{19} = \theta$, $C_{20}=\sqrt{1-\gamma\theta}$, $C_{21}=2\theta$.
\end{proof}

\begin{lem}\label{one_step}
	Assume that (V2) is satisfied. Let $r \in (0, \min\{\delta, 1/2\})$ and $0 < t_0 \le \min\left\{C_{17}, 1/h(r/(2C_{15})), r^6 \right\}.$ For every $x\in\R^d$ let $D_x \subset \R^d$ be a Borel set and suppose that
	$$
	\inf_{y \in B(x,r)} \nu_y \left(D_x \cap B^c(x,r) \right) \ge J(x)
	$$
	for some $J(x)>0$. Then there exists a constant $c>0$ such that for every $0< a \le t_0$
	$$
	\E^x\left(\tau_{B(x,r)}<a,\,X(\tau_{B(x,r)})\in D_x,\,e^{-\int_0^{\tau_{B(x,r)}}V(X_s)\,ds}\right)
	\ge \frac{caJ(x)}{V(x)+1}.
	$$
\end{lem}

\begin{proof}
	We have
	\begin{equation*}
	\begin{split}
	\E^x &\left( \tau_{B(x, r)} < a, X(\tau_{B(x, r)}) \in D_x, e^{-\int_0^{\tau_{B(x,r)}} V(X_s) \, ds} \right) \\
	&\geq \sum_{i=1}^{\infty} \E^x \bigg( \frac{a}{i+1} \leq \tau_{B(x, r)} < \frac{a}{i}, X(\tau_{B(x, r)}) \in D_x \cap B^c (x,r), e^{-\int_0^{\tau_{B(x,r)}} V(X_s) \, ds} \bigg).
	\end{split}
	\end{equation*}
	Because we assume (V2), we may bound this from below by
	\begin{equation*}
	\sum_{i=1}^{\infty} e^{-\frac{a}{i} c_1 (V(x) +1)} \P^x \bigg( \frac{a}{i+1} \leq \tau_{B(x, r)} < \frac{a}{i}, X(\tau_{B(x, r)}) \in D_x \cap B^c (x,r) \bigg).
	\end{equation*}
	By the Ikeda-Watanabe formula we now obtain
	\begin{equation*}
	\int_{B(x,r)} \int_{\frac{a}{i+1}}^{\frac{a}{i}} p_{B(x,r)} (s,x,y) \int_{D_x \cap B^c(x,r)} \, d\nu_y (z) ds dy \geq J(x) \int_{\frac{a}{i+1}}^{\frac{a}{i}} \P^x (\tau_{B(x, r)} >s ) \, ds \geq c_2 J(x) \left(\frac{a}{i} - \frac{a}{i+1} \right),
	\end{equation*}
	because
	\begin{equation*}
	\begin{split}
	\P^x (\tau_{B(x,r)} > s) &\geq \P^x \left(N_s = 0, \tilde{\tau}_{B(x,r)} > s, \tilde{X}_s \in B \left( x, \frac{r}{2} \right) \right) \\
	&= e^{-\hat{\lambda}s} \tilde{\P}^x \left( \tilde{\tau}_{B(x,r)} > s, \tilde{X}_s \in B \left( x, \frac{r}{2} \right) \right) \geq c_2
	\end{split}
	\end{equation*}
	from Lemma \ref{lem_wersja_dla_przekroju}. Hence Lemma 5.2 from \cite{KS2006} shows that there exists a constant $c_3>0$ such that
	\begin{equation*}
	\sum_{i=1}^{\infty} e^{-\frac{a}{i} c_1 (V(x) +1)} \cdot c_2 J(x) \left(\frac{a}{i} - \frac{a}{i+1} \right) \geq c_3 J(x) a \cdot \frac{1}{a c_1(V(x)+1) +1} \geq \frac{c a J(x) }{V(x)+1}.
	\end{equation*}
\end{proof}

\begin{lem}\label{lem_1B_z_dolu}
	Assume (A0), (Z1) and (V2) are satisfied. Let $M>1$ be fixed. Then there exist $r \in (0, \min (\delta, \frac{1}{2}))$, $t_0 > 0$ and positive constants $c_1, c_2, c_3$ such that for any $t \in (0, t_0]$, $x \in \R^d$ we have
	\begin{equation*}
	T_t 1_{B(0,2M)} (x) \geq c_1 \left( \frac{c_2 t}{(V(x)+1)(|x|+1)^{\beta} \log(|x|+2)} \right)^{c_3 \log (|x|+2)}.
	\end{equation*}
\end{lem}

\begin{proof}
	First assume $x \in B(0,M)$.
	\begin{equation*}
	\begin{split}
	\E^x \left( X_t \in B(0,2M), e^{-\int_0^t V(X_s) \, ds} \right) &\geq \E^x \left( X_t \in B(0,2M), \tau_{B(x,1)} > t, e^{-\int_0^t V(X_s) \, ds} \right) \\
	&\geq c_4 \P^x \left( X_t \in B(0,2M), \tau_{B(x,1)} > t \right) \geq c_4 C_{18},
	\end{split}
	\end{equation*}
	because in this case $V(X_s) \leq V((M+1)e_1)$ and we use Lemma \ref{lem_czas_wyjscia}.
	
	Choose $C_{22}$ such that $C_{20} < C_{22} < 1$ and $r$ such that $0 < r < \min \left\{ \delta, \frac{1}{2}, \frac{M(C_{22}- C_{20})}{C_{20}C_{22}}, \frac{M(1-C_{20})}{2(1+C_{20})} \right\}$. Having fixed $r$, put $t_0 = \min\{C_{17}, 1/h(\frac{r}{2C_{15}}), r^6\}$.
By the choice of $r$, for every $|x|\ge M$ we have $C_{20}(|x| + r) + r < |x|$, and hence
$B(0,C_{20}(|x| + r)) \subset B^c(x,r)$.
	
	Now assume $M \leq |x| < \frac{M}{C_{22}}$. For such $x$ we have $C_{20}(|x|+r) < C_{20} \left( \frac{M}{C_{22}} + \frac{M(C_{22}-C_{20})}{C_{20}C_{22}} \right) = M$, hence $B(0, C_{20}(|x|+r)) \subset B(0, M)$. We have
	\begin{equation*}
	\begin{split}
	\E^x &\left( X_t \in B(0, 2M), e^{-\int_0^t V(X_s) \, ds} \right) \\
	&\geq \E^x \left( X_t \in B(0, 2M), \tau_{B(x, r)} < \frac{t}{2}, X(\tau_{B(x, r)}) \in B(0, C_{20}(|x|+r)), e^{-\int_0^t V(X_s) \, ds} \right).
	\end{split}
	\end{equation*}
	From the strong Markov property, this is bounded from below by
	\begin{equation*}
	\begin{multlined}[t] \E^x \bigg( \tau_{B(x, r)} < \frac{t}{2}, X(\tau_{B(x, r)}) \in B(0, C_{20}(|x|+r)), e^{-\int_0^{\tau_{B(x,r)}} V(X_s) \, ds} \\
	\cdot \E^{X(\tau_{B(x,r)})} \left( X_{t-t_1} \in B(0, 2M), e^{-\int_0^{t-t_1} V(X_s) \, ds} \right) \Big\rvert_{t_1=\tau_{B(x,r)}} \bigg). \end{multlined}
	\end{equation*}
	We are now able to use the result we got before for $x \in B(0, M)$ and estimate the last part of the expression above to get
	\begin{equation*}
	c_4 C_{18} \E^x \bigg( \tau_{B(x, r)} < \frac{t}{2}, X(\tau_{B(x, r)}) \in B(0, C_{20}(|x|+r)) , e^{-\int_0^{\tau_{B(x,r)}} V(X_s) \, ds} \bigg).
	\end{equation*}

	Let $y \in B(x,r)$. Note that by \eqref{eq_nu_est_lower} we have $\nu(u) \geq \frac{\underline{C}_{\nu}}{(|u|+1)^{1+\beta}}$ for $u \neq 0$ (as for $0< u \leq 1$ we have $\nu (u) \geq \frac{\underline{C}_{\nu}}{u^{1+\alpha}} \geq  \frac{\underline{C}_{\nu}}{(u+1)^{1+\alpha}} \geq  \frac{\underline{C}_{\nu}}{(u+1)^{1+\beta}}$). By Lemma \ref{lem_geometric_large_scale}, there exists an interval $I$ of length at least $C_{19}(|x|-r)$ such that $y + ua_j(y) \in B(0, C_{20}(|x|+r))$ for one of the possible jump directions $a_j(y)$. Moreover, for $u \in I$ we have $|u| \leq C_{21}(|x|+1)$, so we get
	\begin{equation*}
	\int_{B(0, C_{20}(|x|+r))} \, d\nu_y (z) \geq \int_{I} \nu (u) \, du \geq \int_{I} \frac{c_6}{(|x|+1)^{1+\beta}} \, du \geq \frac{C_{19}c_7|x|}{(|x|+1)^{1+\beta}} \geq \frac{c_8}{(|x|+1)^{\beta}}.
	\end{equation*}
	
	Now we apply Lemma \ref{one_step} with $D_x = B(0, C_{20} (|x| + r))$, $J(x) = \frac{c_8}{(|x|+1)^{\beta}}$ and $a = \frac{t}{2}$. So there exists a constant $C_{23} > 0$ such that
	\begin{equation*}
	T_t 1_{B(0, 2M)} (x) \geq \frac{c_4 C_{18}}{2} \cdot \frac{C_{23}t}{(V(x)+1)(|x|+1)^{\beta}}
	\end{equation*}
	for every $t \in (0, t_0]$ and $ M \leq |x| < \frac{M}{C_{22}}$.
	
	Choose $c_{11} = \frac{1}{2} \min \{ C_{23}, \frac{1}{t_0}\}$ and put
	\begin{equation*}
	b_s (x) = \frac{c_{11} s}{(V(x) + 1)(|x|+1)^{\beta}}
	\end{equation*}
	for $s \in (0, t_0]$. Then $0 < b_s (x) \leq \frac{1}{2}$ for $x \in \R^d$ and $s \in (0, t_0]$. Moreover
	\begin{equation*}
	\frac{C_{23} s}{(V(x) + 1)(|x|+1)^{\beta}} \geq b_s (x).
	\end{equation*}
	We claim that for every $n \in \N_0$, every $s \in (0, t_0]$ and every $|x| < \frac{M}{C_{22}^{n+1}}$
	\begin{equation}\label{eq_zal_indukcja}
	T_s 1_{B(0, 2M)} (x) \geq \frac{c_4 C_{18}}{(n+2)^{n+1}} \left(b_s (x) \right)^{n+1}.
	\end{equation}
	The estimates obtained above show that \eqref{eq_zal_indukcja} holds for $n=0$. Assume that \eqref{eq_zal_indukcja} holds for some $n \in \N_0$.
	
	Let $0 < t \leq t_0$, $\frac{M}{C_{22}^{n+1}} \leq |x| < \frac{M}{C_{22}^{n+2}}$. For such $x$ we have $C_{20} (|x|+r) \leq \frac{C_{20}M}{C_{22}^{n+2}} + \frac{M(C_{22}-C_{20})}{C_{22}^{n+2}} = \frac{M}{C_{22}^{n+1}}$, so $B(0, C_{20}(|x|+r)) \subset B \left( 0, \frac{M}{C_{22}^{n+1}} \right)$ and also $C_{20} (|x| + r) \leq |x|$. We have
	\begin{equation*}
	\begin{split}
	\E^x &\left( X_t \in B(0, 2M), e^{-\int_0^t V(X_s) \, ds} \right) \\
	&\geq \E^x \left( X_t \in B(0, 2M), \tau_{B(x, r)} < \frac{t}{n+3}, X(\tau_{B(x, r)}) \in B(0, C_{20}(|x|+r)), e^{-\int_0^t V(X_s) \, ds} \right).
	\end{split}
	\end{equation*}
	Similarly as before, we use the strong Markov property to get
	\begin{equation*}
	\begin{multlined}[t] \E^x \bigg( \tau_{B(x, r)} < \frac{t}{n+3}, X(\tau_{B(x, r)}) \in B(0, C_{20}(|x|+r)), \\
	e^{-\int_0^{\tau_{B(x,r)}} V(X_s) \, ds} \cdot \E^{X(\tau_{B(x,r)})} \left( X_{t-t_1} \in B(0, 2M), e^{-\int_0^{t-t_1} V(X_s) \, ds} \right) \Big\rvert_{t_1=\tau_{B(x,r)}} \bigg). \end{multlined}
	\end{equation*}
	and hence the induction hypothesis may be applied. Indeed, if $X(\tau_{B(x, r)}) \in B(0, C_{20}(|x|+r))$, then $|X(\tau_{B(x,r)})| < \frac{M}{C_{22}^{n+1}}$. Moreover, $t-\tau_{B(x,r)} \geq \frac{(n+2)t}{n+3}$ and $|x| \geq |X(\tau_{B(x,r)})|$. Since $V$ is radially nondecreasing, we obtain $b_{t - \tau_{B(x, r)}} (X (\tau_{B(x, r)})) \geq \frac{n+2}{n+3} b_t (x)$. Hence $T_t 1_{B(0,2M)} (x)$ is bounded from below by
	\begin{equation*}
	\frac{c_4 C_{18}}{(n+2)^{n+1}} \left( \frac{n+2}{n+3} b_t (x) \right)^{n+1} \E^x \bigg( \tau_{B(x, r)} < \frac{t}{n+3}, X(\tau_{B(x, r)}) \in B(0, C_{20}(|x|+r)), e^{-\int_0^{\tau_{B(x,r)}} V(X_s) \, ds} \bigg).
	\end{equation*}

	We apply Lemma \ref{one_step} with $D_x = B(0, C_{20}(|x|+r))$, $J(x) = \frac{c_8}{(|x|+1)^\beta}$ and $a = \frac{t}{n+3}$. We get
	\begin{equation*}
	T_t 1_{B(0, 2M)} (x) \geq \frac{c_4 C_{18}}{(n+3)^{n+1}} \left( b_t(x) \right)^{n+1} \cdot \frac{C_{23}t}{(n+3)(V(x)+1)(|x|+1)^\beta} \geq \frac{c_4 C_{18}}{(n+3)^{n+2}} \left( b_t (x) \right)^{n+2}.
	\end{equation*}
	
	For $|x| < \frac{M}{C_{22}^{n+1}}$ the same estimate follows directly from the induction hypothesis, because $b_t (x) \leq 1$. Therefore \eqref{eq_zal_indukcja} holds with $n+1$ in place of $n$.
	
	Let $|x| \geq M$ and choose $n \in \N_0$ such that $\frac{M}{C_{22}^n} \leq |x| < \frac{M}{C_{22}^{n+1}}$. Since $C_{22} \in (0,1)$ there exists $c_{12}>0$ such that $n+1 < n+2 \leq c_{12} \log(|x|+2)$.	Consequently, we get
	\begin{equation*}
	\begin{split}
	T_t 1_{B(0,2M)} (x) &\geq \frac{c_4C_{18}}{(n+2)^{n+1}} \left( \frac{c_{11} t}{(V(x)+1) (|x|+1)^{\beta}} \right)^{n+1} \\
	&\geq c_4C_{18} \left( \frac{c_{11} t}{(V(x)+1) (|x|+1)^{\beta} c_{12} \log(|x|+2)} \right)^{c_{12} \log(|x|+2)}.
	\end{split}
	\end{equation*}
	For $|x| < M$, the same estimate follows from the first part of the proof after decreasing the multiplicative constant if necessary.
\end{proof}

\begin{proof}[Proof of Theorem \ref{lower_ground_estimates_WUSC}]
	Let $M=2$ and $r$ be chosen as in Lemma \ref{lem_1B_z_dolu}. Put $t_0 = \min\{C_{17}, 1/h(\frac{r}{2C_{15}}), r^6\}$ and fix $t \in (0, t_0]$. Then by Lemma \ref{lem_1B_z_dolu} we obtain
	\begin{equation*}
	\begin{split}
	\frac{\varphi(x)}{\|\varphi\|_\infty} &= \frac{1}{\|\varphi\|_\infty} \cdot e^{\lambda t} T_t \varphi(x) \geq \frac{1}{\|\varphi\|_\infty} \cdot e^{\lambda t} T_t (\varphi 1_{B(0,4)}) (x) \geq \frac{1}{\|\varphi\|_\infty} \cdot e^{\lambda t} \min_{x \in \overline{B(0,4)}} \varphi (x) T_t 1_{B(0, 4)} (x) \\
	&\geq \frac{1}{\|\varphi\|_\infty} \cdot e^{\lambda t} \min_{x \in \overline{B(0,4)}} \varphi (x) \cdot c_1 \left( \frac{c_2 t}{(V(x)+1)(|x|+1)^{\beta} \log(|x|+2)} \right)^{c_3 \log (|x|+2)}.
	\end{split}
	\end{equation*}
	Since $t>0$ is fixed, by considering separately the cases $|x| \leq 1$ and $|x| > 1$ and by decreasing the multiplicative constant and increasing the constant in the exponent if necessary, the fixed factor $c_2t$ can be absorbed into the constants. Hence
	\begin{equation*}
	\frac{\varphi(x)}{\|\varphi\|_\infty} \geq c_4 \left( \frac{1}{(V(x)+1)(|x|+1)^{\beta} \log(|x|+2)} \right)^{c_5 \log (|x|+2)}.
	\end{equation*}
\end{proof}

Fix $C_{26} = \frac{\eta_4}{2}$.

\begin{lem}\label{lem_geometric_bounded_jumps}
There exist constants
$C_{24}\in(0,1)$ and $C_{25}>0$ such that for every
$x\in\R^d$ with $|x|>1$ there exist
$j\in\{1,\ldots,d\}$ and an interval $I_x\subset\R$ satisfying $|I_x|\geq C_{25},$ and such that, for every $u\in I_x$,
$$
x+u a_j(x)\in B(0,|x|-C_{24})
\qquad\text{and}\qquad
0<|u|\leq C_{26}.
$$
\end{lem}

\begin{proof}
As in the proof of Lemma \ref{lem_geometric_large_scale}, there exists
$\gamma>0$ such that for every unit vector $e\in\R^d$ and every
$x\in\R^d$,
$$
\max_{1\leq j\leq d}
\left|\langle e,a_j(x)\rangle\right|\geq\gamma.
$$
Put
$$
q_* = \min\left\{
C_{26},\frac{\gamma}{2\kappa_A^2},\frac{2}{\gamma}
\right\}.
$$
Fix $x\in\R^d$ with $|x|>1$, put $e=x/|x|$, and choose
$j\in\{1,\ldots,d\}$ and $\sigma\in\{-1,1\}$ such that $\langle e,\sigma a_j(x)\rangle\leq-\gamma.$ Define
$$
I_x=\left\{\sigma q:q\in\left[\frac{q_*}{2},q_*\right]\right\}.
$$
Then $|I_x|=q_*/2$ and $0<|u|\leq C_{26}$ for every $u\in I_x$.

If $u=\sigma q\in I_x$, then
$$
\begin{aligned}
|x+u a_j(x)|^2
&=|x|^2+2q|x|\langle e,\sigma a_j(x)\rangle
  +q^2|a_j(x)|^2 \leq |x|^2-2\gamma q|x|+\kappa_A^2q^2\\
&\leq |x|^2-\frac{3}{2}\gamma q|x| \leq |x|^2-\frac{3}{4}\gamma q_*|x|.
\end{aligned}
$$
Therefore, with $C_{24} ={\gamma q_*}/{4}$ and $C_{25} = {q_*}/{2}$, we have
$|x + u a_j(x)|^2 \le (|x| - C_{24})^2$. Since $q_*\leq2/\gamma$, we have $C_{24}\leq1/2$, and hence
$|x|-C_{24}>0$. This proves the assertion.
\end{proof}

\begin{lem}\label{lem_1B_z_dolu2}
	Assume (V2) is satisfied. Let $M>\frac{3}{2}$ be fixed. Then there exist $r \in (0, \min (\delta, \frac{1}{2}))$, $t_0 >0$ and positive constants $c_1, c_2, c_3$ such that for any $x \in \R^d$ and $t \in (0, t_0]$ we have
	\begin{equation*}
		T_t 1_{B(0,2M)} (x) \geq c_1 \left( \frac{c_2 t}{(V(x)+1)(|x|+1)} \right)^{c_3(|x|+1)}.
	\end{equation*}
\end{lem}

\begin{proof}
	For $x \in B(0,M)$ we have, just like in Lemma \ref{lem_1B_z_dolu},
	\begin{equation*}
		\E^x \left( X_t \in B(0, 2M), e^{-\int_0^t V(X_s) \, ds} \right) \geq c_4 C_{18}.
	\end{equation*}
	
	Now choose $r$ such that $0 < r < \min \{ \delta, \frac{1}{2}, \frac{1}{3} C_{24}, M-1\}$. Having fixed $r$, put $t_0 = \min\{C_{17}, 1/h(\frac{r}{2C_{15}}), r^6\}$. Note that for every $|x|\geq M$, $B(0,|x|-2r)\subset B^c(x,r)$. If we now assume $M \leq |x| < M + r$, then for such $x$ we have $|x| + r - C_{24} < |x| - 2r < M - r$, hence $B(0, |x|-2r)) \subset B(0, M)$. So we may repeat the beginning of the induction in Lemma \ref{lem_1B_z_dolu}, replacing $C_{20}(|x|+r)$ by $|x| - 2r$ and taking $M \leq |x| < M + r$ instead of $M \leq |x| < \frac{M}{C_{22}}$.
	
	Let $y\in B(x,r)$. Since $C_{26}<\eta_4$, Assumption (Z0) implies that $\nu(C_{26})>0$. Moreover, by the symmetry of $\nu$ and its
	monotonicity on $(0,\infty)$, we have
	$\nu(u)\geq\nu(C_{26})$ for $0<|u|\leq C_{26}$. Put $c_5=\nu(C_{26})$.
	\begin{equation*}
		\int_{B(0, |x|-2r))} \, d\nu_y (z) \geq \int_{I} \nu (u) \, du \geq c_5 |I| \geq c_5 C_{25} = c_6,
	\end{equation*}
	Indeed, for $y\in B(x,r)$ we have $|y|>1$. Hence, by Lemma \ref{lem_geometric_bounded_jumps}, there exist $j=j(y)\in\{1,\ldots,d\}$ and an interval $I=I_y$ of length at least $C_{25}$ such that
	$$
		y+u a_j(y)\in B(0,|y|-C_{24})
		\subset B(0,|x|+r-C_{24})
		\subset B(0,|x|-2r)
	$$
	and $0<|u|\leq C_{26}$ for every $u\in I$.
	
	We apply Lemma \ref{one_step} with $D_x = B(0, |x|-2r)$, $J(x) = c_6$ and $a = \frac{t}{2}$. Hence there exists a constant $C_{27} >0$ independent of $t$ and $x$ such that
	\begin{equation*}
		T_t 1_{B(0,2M)} (x) \geq \frac{c_4 C_{18}}{2} \cdot \frac{C_{27} t}{V(x)+1}
	\end{equation*}
	for every $t \in (0, t_0]$ and $x$ such that $M \leq |x| < M+r$.
	
	Choose $C_{28} = \frac{1}{2} \min \{C_{27}, \frac{1}{t_0}\}$. We define
	\begin{equation*}
	d_s (x) = \frac{C_{28} s}{V(x) + 1}.
	\end{equation*}
	We claim that for every $n \in \N_0$, every $s \in (0, t_0]$ and every $|x| < M + (n+1)r$
	\begin{equation*}
	T_s 1_{B(0, 2M)} (x) \geq \frac{c_4 C_{18}}{(n+2)^{n+1}} \left(d_s (x) \right)^{n+1}.
	\end{equation*}
	We already saw that this is true for $n=0$. Now we repeat the induction in Lemma \ref{lem_1B_z_dolu}, replacing the condition $\frac{M}{C_{22}^{n+1}} \leq |x| < \frac{M}{C_{22}^{n+2}}$ by $M + (n+1)r \leq |x| < M+ (n+2)r$, $B(0, C_{20}(|x|+r))$ by $B(0, |x|-2r)$ and the function $b_s$ by $d_s$. We apply Lemma \ref{one_step} with $D_x = B(0, |x|-2r)$, $J(x) = c_6$ and $a = \frac{t}{n+3}$. 
Indeed, writing $\tau = \tau_{B(x,r)}$, if $M + (n + 1) r \le |x| < M + (n + 2) r$ and
$X(\tau)\in B(0,|x| - 2r)$, then $|X(\tau)| < M + nr$. Moreover, on $\{\tau<t/(n + 3)\}$, the radial monotonicity of $V$ gives
$$
d_{t-\tau}(X(\tau)) \ge \frac{n + 2}{n + 3}d_t(x).
$$
Hence, as in the proof of Lemma \ref{lem_1B_z_dolu},
$$
T_t1_{B(0,2M)}(x) \ge \frac{c_4 C_{18}}{(n + 3)^{n + 2}} \bigl(d_t(x)\bigr)^{n + 2},
$$
which completes the induction.
	
	Let $|x| \geq M$ and choose $n \in \N_0$ such that $M +nr \leq |x| < M+(n+1)r$. There exists $c_7$ such that $n+1 < n+ 2 \leq c_7 (|x|+1)$. Consequently, we get
	\begin{equation*}
		T_t 1_{B(0,2M)} (x) \geq c_4C_{18} \left( \frac{C_{28} t}{(V(x)+1) c_{10}(|x|+1)} \right)^{c_7 (|x|+1)}
	\end{equation*}
	For $|x| < M$, the same estimate follows from the first part of the proof after decreasing the multiplicative constant if necessary.
\end{proof}

\begin{proof}[Proof of Theorem \ref{lower_ground_estimates}]
	We repeat the proof of Theorem \ref{lower_ground_estimates_WUSC} replacing the result from Lemma \ref{lem_1B_z_dolu} by Lemma \ref{lem_1B_z_dolu2}.
\end{proof}

\section{Examples}

In this section, we give examples of matrices satisfying assumptions (A0), processes satisfying (Z0) or (Z1) and potentials satisfying (V0), (V1), (V2) or (V3).

\subsection{Examples of coefficient matrices}

The following examples satisfy assumptions (A0).

\begin{example}
	Let $A(x) \equiv A_0$, where $A_0$ is a $d \times d$ matrix satisfying $\det (A_0) > 0$.
\end{example}

\begin{example}\label{ex_norma}
	Let $d=2$ and
	\begin{equation*}
		A(x) = \begin{pmatrix}
			\cos(|x|) & \sin(|x|) \\
			-\sin(|x|) & \cos(|x|)
		\end{pmatrix},
	\end{equation*}
	so we have a rotation matrix, where the angle of the rotation depends only on the distance from the origin.
\end{example}

\begin{example}
	Let $a_{ii} (x) = \frac{2+x_i^2}{1+x_i^2}$ and $a_{ij}(x) = 0$ for all $i \neq j$, $i,j \in \{1, \ldots, d\}$.
\end{example}

\begin{example}
	Let $a_{ij}(x) = (2j + e^{-|x_j|})^{i-1}$. It may be checked that this satisfies (A0) using the Vandermonde determinant formula. In this example, the matrices are in some sense similar to the constant $a_{ij} (x) = (2j)^{i-1}$ and $a_j (x)$ depends only on the coordinate $x_j$.
\end{example}

\subsection{Examples of driving Lévy processes}

\begin{example}\label{ex_stable}
	Let $Z_t^{(1)},\ldots,Z_t^{(d)}$ be independent one-dimensional, symmetric $\alpha_0$-stable processes, where $\alpha_0 \in (0, 2)$.
\end{example}

\begin{example}\label{ex_sum}
	Let $Y_t^{(1)}, \dots, Y_t^{(d)}$ and $\mathcal{Y}_t^{(1)}, \dots, \mathcal{Y}_t^{(d)}$ be one-dimensional, independent processes, such that $Y_t^{(i)}$ are symmetric $\alpha_1$- stable and $\mathcal{Y}_t^{(i)}$ are symmetric $\alpha_2$-stable for each $i \in \{1, \dots , d\}$ and $0< \alpha_1 < \alpha_2 < 2$. Then we define $Z_t^{(i)} = Y_t^{(i)} + \mathcal{Y}_t^{(i)}$.
\end{example}

\begin{example}\label{ex_relativistic}
	Let $Z_t^{(1)},\ldots,Z_t^{(d)}$ be independent one-dimensional, relativistic $\alpha_0$-stable processes with $\psi (\xi) = (m^{\frac{2}{\alpha_0}} + |\xi|^2)^{\frac{\alpha_0}{2}} - m$, where $m>0$ and $\alpha_0 \in (0, 2)$.
\end{example}

\begin{example}\label{ex_truncated}
	Let $Z_t^{(1)},\ldots,Z_t^{(d)}$ be independent pure-jump symmetric L{\'e}vy processes in $\R$ with the L{\'e}vy density $\nu(x)$ given by the formula
	\[ \nu(x) = \left\{              
	\begin{array}{ll}  \mathcal{A}_{\alpha_0} |x|^{-1-\alpha_0}& \text{for} \quad x \in (-1,1)\setminus \{0\},\\
		0 & \text{for} \quad |x| > 1,          \end{array}       
	\right. \]
	where $\mathcal{A}_{\alpha_0} |x|^{-1-\alpha_0}$ is the L{\'e}vy density  for the standard one-dimensional, symmetric $\alpha_0$-stable process, $\alpha_0 \in (0,2)$.
\end{example}

\begin{table}
	\caption{Processes satisfying (Z0) or (Z1)}
	\label{tab_procesy}
	\begin{center}
		\begin{tabular}{|c||c|c|c|}
			\hline
			& (Z0) & (Z1) & Parameters \\
			\hline\hline
			$\alpha_0$-stable & Yes & Yes & $\alpha = \beta = \alpha_0$ \\
			\hline
			Sum of $\alpha_1$ and $\alpha_2$-stable & Yes & Yes & $\alpha = \alpha_1$, $\beta = \alpha_2$ \\
			\hline
			Relativistic $\alpha_0$-stable & Yes & No & $\alpha = \beta = \alpha_0$ \\
			\hline
			Truncated $\alpha_0$-stable & Yes & No & $\alpha = \beta =\alpha_0$ \\
			\hline
		\end{tabular}
	\end{center}
\end{table}

\subsection{Examples of confining potentials}

\begin{example}\label{ex_potega}
	Let $V(x) = |x|^b$, where $b$ is a positive real number. Then $V$ satisfies assumption (V3).
\end{example}

\begin{example}\label{ex_wykladniczy}
	Let $V(x) = e^{b |x|}$, where $b$ is a positive real number. Then (V3) is satisfied.
\end{example}

\begin{example}\label{ex_log}
	Let $V(x) = \log(|x|+2)$. Then $V$ satisfies (V2), but not (V3).
\end{example}

\begin{example}\label{ex_nieradialny}
	Let $V(x) = \sum_{i=1}^d |x_i|^{b_i}$, where $b_i$ are positive real numbers and $(b_1, \ldots, b_d) \neq (2, \ldots, 2)$. Then $V$ satisfies (V1), but not (V2).
\end{example}

\subsection{Ground state bounds for selected models}

In all examples below, $A$ is any coefficient matrix satisfying (A0).

Now we present the estimates of $\frac{\varphi(x)}{\|\varphi\|_{\infty}}$ obtained from our results for some examples of processes and potentials.

\begin{example}
	Let $Z_t^{(i)}$ be $\alpha_0$-stable, as in Example \ref{ex_stable}, and $V(x) = |x|^b$, as in \ref{ex_potega}. Then we get the upper estimate $c_1(|x|+1)^{-(1+b+\alpha_0)}$, by Theorem \ref{ground_estimates_log}, and the lower bound $c_2 ((|x|^b+1)(|x|+1)^{\alpha_0}\log(|x|+2) )^{-c_3\log(|x|+2)}$, by Theorem \ref{lower_ground_estimates_WUSC}.
\end{example}

\begin{example}
	Let $Z_t^{(i)}$ be the sum of $\alpha_1$ and $\alpha_2$-stable processes, as in Example \ref{ex_sum}, and $V(x) = e^{b |x|}$, as in Example \ref{ex_wykladniczy}. Then we get the upper bound $c_1 ((e^{b|x|}+1)(|x|+1))^{-(1+\alpha_1)}$, by Theorem \ref{ground_estimates_log}, and the lower bound $c_2 ((e^{b|x|}+1)(|x|+1)^{\alpha_2}\log(|x|+2))^{-c_3 \log(|x|+2)}$, by Theorem \ref{lower_ground_estimates_WUSC}.
\end{example}

\begin{example}
	Let $Z_t^{(i)}$ be the truncated process, as in Example \ref{ex_truncated}, and $V(x) = \log(|x|+2)$, as in Example \ref{ex_log}. Then we get the upper bound $c_1 (\log(|x|+2) + 1)^{-1}$, by Theorem \ref{ground_estimates}, and the lower estimate $c_2 ((\log(|x|+2)+1)(|x|+1))^{-c_3 (|x|+1)}$, by Theorem \ref{lower_ground_estimates}.
\end{example}

\begin{example}
	Take any process satisfying (Z0) and $V(x) = \sum_{i=1}^d |x_i|^{b_i}$, as in Example \ref{ex_nieradialny}. Then we get the upper estimate $c_1 (\sum_{i=1}^d |x_i|^{b_i} + 1)^{-1}$ from Theorem \ref{ground_estimates}. Assumption (V2) is not satisfied, so we don't get a lower estimate in this case.
\end{example}

\section*{Statement on AI use}

AI was used solely for language editing of some parts of this paper.

\end{document}